\documentclass[9pt,reqno]{amsart}
\usepackage{amsmath,amssymb,latexsym,soul,cite,mathrsfs}
\usepackage{color,enumitem,graphicx}
\usepackage[colorlinks=true,urlcolor=blue,
citecolor=red,linkcolor=blue,linktocpage,pdfpagelabels,
bookmarksnumbered,bookmarksopen]{hyperref}
\usepackage[english]{babel}
\usepackage{enumitem}

\usepackage{float}
\usepackage[table,xcdraw]{xcolor}

\usepackage[left=1.4cm,right=1.4cm,top=1.5cm,bottom=1.5cm]{geometry}

\makeatletter
\newcommand{\leqnomode}{\tagsleft@true}
\newcommand{\reqnomode}{\tagsleft@false}
\makeatother

\usepackage{booktabs}   
\usepackage{array}      
\usepackage{multirow}   

\date{}
\def\nd{\noindent}
\def\thend{\rule{3mm}{3mm}}
\newtheorem{theorem}{Theorem}[section]
\newtheorem{definition}{Definition}[section]

\newtheorem{proposition}{Proposition}[section]
\newtheorem{lemma}{Lemma}[section]
\newtheorem{remark}{Remark}[section]
\newtheorem{exm}{Example}[section]

\begin{document}

\title[Kirchhoff-type elliptic problems with critical growth: existence and asymptotic behavior]{Kirchhoff-type elliptic problems with critical growth: existence and asymptotic behavior}

\author{Eduardo D. Lima}
\address{Eduardo D. Lima \newline  Universidade Federal de São Carlos, UFSCar, São Carlos-SP, Brazil}
\email{\tt eduardo.dias@ufnt.edu.br}

\author{Olímpio H. Miyagaki}
\address{Olímpio H. Miyagaki \newline Universidade Federal de São Carlos, UFSCar, São Carlos-SP, Brazil}
\email{\tt olimpio@ufscar.br}
\thanks{The first author was partially supported by the São Paulo Research Foundation (FAPESP), Brazil. Process Number 2025/12051-6. The second author was partially supported by CNPq with grant 303256/2022-1 and FAPESP with grant 2022/16407-1. The third author was partially supported by CNPq with grant 310440/2025-4.}

\author{Edcarlos D. Silva}
\address{Edcarlos D. Silva \newline  Universidade Federal de Goi\'as, UFG, Goi\^ania-GO, Brazil}
\email{\tt edcarlos@ufg.br}
\thanks{Corresponding author: edcarlos@ufg.br}

\author{Anouar Bahrouni}
\address{Anouar Bahrouni \newline Mathematics Department, Faculty of Sciences, University of Monastir, 5019 Monastir, Tunisia}
\email{\tt bahrounianouar@yahoo.fr}


\begin{abstract}
This work investigates the existence, regularity, and asymptotic behavior of
solutions for a nonlocal Kirchhoff-type elliptic problem in $\mathbb{R}^N$,
$N\geq 3$, with a nonlinearity involving a competition between a superlinear
term with weight $a(x)$ and a critical Sobolev term. The Kirchhoff function is
given by $m(t)=\alpha_1+\alpha_2 t^{\sigma}$\!, with $\alpha_1,\alpha_2>0$ and
$0<\sigma<\frac{2}{N-2}$, and the potential $V$ satisfies a compactness condition. We prove the existence of a nontrivial weak solution via
the minimization method on the Nehari manifold, combined with fine estimates on
the energy levels and the Concentration Compactness Principle of Lions. We show
that the Nehari manifold reduces to the component on which the energy functional
is coercive, and we prove that the minimization level lies below a critical
threshold, which allows us to recover compactness. Moreover, we establish
that any weak solution belongs to $C_{\mathrm{loc}}^{2,\eta}(\mathbb{R}^{N})$
for some $\eta\!\in\!(0,1)$, and we study the asymptotic behavior of the solution
when the parameter goes to infinity. Our results contribute to the understanding
of the interplay between nonlocal effects and critical nonlinearities in elliptic
problems defined on unbounded domains.
\end{abstract}

\maketitle
\section{Introduction}
In recent years, an increasing amount of research has been devoted to the study
of nonlocal elliptic problems, motivated not only by theoretical questions
arising naturally in functional analysis and partial differential equations,
but also by their applications to several physical and biological phenomena.
In particular, Kirchhoff-type equations appear naturally in the study of
vibrations of elastic strings and membranes, where the displacement is governed
not only by a local operator, but also by the total energy of the system.
The model introduced by Kirchhoff \cite{kirchhoff} in 1883 is described by
\begin{equation}\label{disue74}
\rho h u_{tt}
- \left\{
\alpha_0+\frac{Eh}{2L}\!\int_0^L |u_x|^2 dx\!
\right\}u_{xx}
+\varepsilon u_x+\mathcal{Z}(x,u)=0,
\end{equation}
where $u(t,x)$ denotes the lateral displacement at time $t$ and spatial position
$x$; $\rho$ represents the mass density; $\alpha_0$ is the initial tension;
$h$ denotes the cross-sectional area; $E$ stands for the Young modulus of the
material; $L$ is the length of the string; $\varepsilon$ denotes the modulus of
resistance and $\mathcal{Z}(x,u)$ represents the external force applied to the
system. It is important to emphasize that, due to the variation of the length
of the string during the vibration process, equation \eqref{disue74} can be
regarded as an extension of the classical D'Alembert wave equation. We also
point out that nonlocal elliptic problems arise in other contexts, such as in
the modeling of biological systems. Therefore, the variable $u$ may be
associated with a phenomenon whose dynamics depends on its own average, as
happens, for instance, in the description of population density. Moreover, a
parabolic version of the Kirchhoff equation may, in principle, be used to
describe the growth and movement of a given species. For further results and
related applications, we refer the interested reader to \cite{alves, eisley,
mati, orig} and the references therein.

In this work, we establish the existence of a solution for an elliptic
Kirchhoff-type problem in $\mathbb{R}^N$, involving a critical nonlinearity of
superlinear nature. More precisely, we consider the following nonlocal elliptic
problem:
\begin{equation}\label{edu0123}\tag{$\mathcal{P}$}
\begin{cases}
- m\left(\|\nabla u\|_2^2\right) \Delta u + V(x) u
= \lambda a(x)|u|^{q-2} u + |u|^{2^*\!-2} u\ \text{in } \mathbb{R}^N\!, \\
u\!\in\! H^1(\mathbb{R}^N),
\end{cases}
\end{equation}
where $\lambda>0$ is a parameter, $N\geq 3$ and
$2<2(\sigma+1)<q<2^*\!:=\!\frac{2N}{N-2}$, with
$0<\sigma<\frac{2}{N-2}$. The potential
$V\!:\mathbb{R}^N\!\to\mathbb{R}$ belongs to
$L^\infty_{\mathrm{loc}}(\mathbb{R}^N)$, is bounded from below by a positive
constant, and satisfies the condition introduced by Bartsch and Wang in
\cite{kaduet} in order to overcome the lack of compactness. We also assume that
the weight function $a$ satisfies suitable hypotheses; for instance,
$a\!\in\! L^\infty(\mathbb{R}^N)$ and is positive on a set of positive measure.
The Kirchhoff function $m\!:\mathbb{R}^+\!\to\mathbb{R}^+$ is given by
\[
m(t)=\alpha_1+\alpha_2 t^\sigma\!,\ \text{for all } t\!\in\!\mathbb{R}^+ \,
\hbox{and}\ \alpha_1,\alpha_2>0.
\]
The presence of the Kirchhoff function $m$ makes the problem nonlocal, in the
sense that the coefficient multiplying the Laplacian operator depends on the
norm of the gradient of the solution in the entire space $\mathbb{R}^N$. This
nonlocal nature, combined with the superlinear term $\lambda a(x)|u|^{q-2}u$,
gives rise to substantial difficulties in the variational analysis of problem
\eqref{edu0123}. Indeed, unlike the classical local elliptic problems, the
energy functional associated with \eqref{edu0123} is not quadratic in the
gradient term, and the nonlocal coefficient introduces a competition between
the linear and nonlinear parts of the functional that requires a careful
analysis. Moreover, the presence of the critical Sobolev term
$|u|^{2^*\!-2}u$ introduces an additional difficulty related to the lack of
compactness of the Sobolev embedding
$H^1(\mathbb{R}^N)\!\hookrightarrow\! L^{2^*}\!(\mathbb{R}^N)$.

The study of elliptic problems with critical Sobolev growth is a classical and
challenging topic in nonlinear analysis. Since the seminal works of Brezis and
Nirenberg \cite{brezis1983} and Pohozaev \cite{pohozaev1965}, the lack of
compactness of the Sobolev embedding has been recognized as one of the main
difficulties in establishing existence and multiplicity results. In the case
of bounded domains, concentration phenomena may occur at points where the
critical nonlinearity achieves its maximum, while in the whole space additional
difficulties arise due to the possible loss of mass at infinity. These issues
have motivated the development of several sophisticated techniques, including
the Concentration Compactness Principle of Lions \cite{lions1985}, the profile
decomposition method, and the use of suitable energy thresholds below which
compactness is restored. In this work, we contribute to this line of research
by addressing a nonlocal Kirchhoff-type problem with critical growth in the
whole space, where the competition between the nonlocal coefficient and the
critical nonlinearity introduces new challenges that require a careful
combination of variational and compactness arguments.

Nonlocal elliptic Kirchhoff-type problems with critical growth have received
considerable attention in recent years. The main difficulties associated with
such problems arise from the lack of compactness of the Sobolev embedding
$H^1(\mathbb{R}^N)\!\hookrightarrow\! L^{2^*}\!(\mathbb{R}^N)$. Thus, the
existence of nontrivial solutions for problem \eqref{edu0123} is, in general,
a highly nontrivial issue. To overcome these difficulties, such problems have
been extensively studied in the literature through different approaches,
including truncation arguments, variational methods, minimization on the Nehari
manifold and Ljusternik-Schnirelmann category theory. On this subject, we
refer the interested reader to the important works \cite{han1, kaye, bila1, kale, beco7,
ascro12, marcel, olimpio, dei01, dei023, rodules} and the references therein.

We point out that problem \eqref{edu0123} was motivated by the work
\cite{libra12}, where the authors studied a class of nonlocal elliptic problems
driven by the Kirchhoff operator in $\mathbb{R}^N$. More precisely, they
considered the following equation:
\[
- m\left(\|\nabla u\|_2^2\right)\Delta u + V(x)u
= \lambda a(x)|u|^{q-2}u - \theta b(x)|u|^{p-2}u\ \text{in } \mathbb{R}^N\!,
\]
with $u\!\in\! H^1(\mathbb{R}^N)$ and
$2<2(\sigma+1)<q<p<2^*$\!. The main difference between their problem and the one
considered in the present paper lies in the nonlinear term on the right-hand
side. Indeed, in our case, the term $-\theta b(x)|u|^{p-2}u$ is replaced by the
critical term $+|u|^{2^*\!-2}u$. Thus, unlike \cite{libra12}, our problem
involves a nonlinearity with critical Sobolev growth, which gives rise to
additional difficulties related to the lack of compactness of the Sobolev
embedding in $\mathbb{R}^N$\!. In \cite{libra12}, the authors proved the existence
of at least two distinct nontrivial solutions, one of them being a ground state
solution. Moreover, they also established a nonexistence result for suitable
ranges of the parameters $\lambda,\theta>0$. Their approach is based on the
minimization method over the Nehari manifold combined with the nonlinear
Rayleigh quotient method. Although our problem is inspired by that work, we do
not employ the nonlinear Rayleigh quotient method here. Instead, we treat the
critical case by means of a different variational argument.

The main motivation for this work comes from the desire to understand the
interplay between nonlocal effects and critical nonlinearities in elliptic
problems posed in the whole space. While there is a vast literature on
Kirchhoff-type problems with subcritical growth and on local elliptic problems
with critical growth, the combination of these two features has received less
attention. In particular, the problem considered in this paper involves a
competition between a superlinear term with a weight function and a critical
term in the Sobolev sense, which requires a delicate balance between the
nonlocal coefficient and the critical nonlinearity. To the best of our
knowledge, this is the first work to address this specific class of problems
using the Nehari manifold method together with the Concentration Compactness
Principle. Moreover, the associated Kirchhoff problem is defined in the whole
space $\mathbb{R}^N$ with $N\!\geq 3$.

In order to overcome the difficulties described above, we employ a variational
approach based on the Nehari manifold method. More precisely, we associate
with problem \eqref{edu0123} an energy functional
$J_{\lambda}\!:X\!\to\mathbb{R}$ and show that its critical points correspond
to weak solutions of the problem. We then analyze the functional $J_{\lambda}$
restricted to the Nehari manifold $\mathcal{N}_{\lambda}$, defined by
\[
\mathcal{N}_{\lambda}
\!=\!\left\{ u \!\in\! X\backslash\{0\}\!: J_{\lambda}'(u)u = 0
\right\}\!.
\]
This restriction is fundamental, since it allows us to recover relevant
variational information on a natural constraint set, where suitable minimizers
of $J_{\lambda}$ on $\mathcal{N}_{\lambda}$ can be identified as critical
points of the original functional and, consequently, as weak solutions of
problem \eqref{edu0123}. The main advantage of working on the Nehari manifold
is that the energy functional becomes coercive on this set, even though it is
not coercive on the whole space $X$. This coercivity is essential for obtaining
the existence of a minimizer, which is the first step toward establishing the
existence of a nontrivial weak solution.

A main difficulty in applying the Nehari manifold method lies in the possible
existence of subsets on which the energy functional does not behave properly.
To overcome this issue, we analyze the decomposition of the Nehari manifold
into the components $\mathcal{N}_{\lambda}^-$, $\mathcal{N}_{\lambda}^+$ and
$\mathcal{N}_{\lambda}^0$, according to the usual classification. In this work,
we prove that $\mathcal{N}_{\lambda}^+$ and $\mathcal{N}_{\lambda}^0$ are empty.
As a consequence, the Nehari manifold reduces entirely to the component
$\mathcal{N}_{\lambda}^-$, on which the energy functional $J_{\lambda}$ is
coercive and attains its global minimum. Therefore, problem \eqref{edu0123}
admits a nontrivial solution which coincides exactly with the Nehari minimizer.
This is a significant improvement over previous approaches, since it allows us
to avoid the use of more sophisticated topological methods, such as
Ljusternik-Schnirelmann category theory, and to obtain a solution with minimal
energy.

In order to ensure the compactness required for the existence of a minimizer,
we make use of the Lions Concentration-Compactness Principle \cite{lions1985},
which is a fundamental tool in the study of critical problems on unbounded
domains. This result allows us to control the loss of compactness caused by
the critical term $|u|^{2^*\!-2}u$ and by the fact that the problem is posed
in the whole space $\mathbb{R}^N$\!. However, for the Concentration Compactness
Principle to be successfully applied, a precise control of the energy level
associated with the Palais-Smale sequence is required. More specifically, we
need to prove that this level lies below a suitable critical $c_*$, below which
concentration phenomena cannot occur. Under suitable assumptions on the
parameter $\lambda$, the potential $V$ and the weight function $a$, we prove
that the level $c_{\mathcal{N}_{\lambda}^-}$ can be estimated below the
critical threshold
\begin{equation*}
c_*\!:= \dfrac{1}{N}(\alpha_1 \mathcal{S}_2)^{\!\frac{N}{2}}\!+\!
\left(\!\dfrac{2^*\!-2(\sigma+1)}{2^* 2(\sigma+1)}\!\right)\!
\alpha_2^{\frac{2^*}{2^*\!-2(\sigma+1)}}
\mathcal{S}_2^{\frac{2^*\!(\sigma+1)}{2^*\!-2(\sigma+1)}}\!> 0,
\end{equation*}
where $\mathcal{S}_2>0$ denotes the best constant for the Sobolev embedding
$\mathcal{D}^{1,2}(\mathbb{R}^N)\!\hookrightarrow\! L^{2^*}\!(\mathbb{R}^N)$.
This condition is crucial, since it allows us to recover the compactness of
Palais-Smale sequences. The constant $c_*$ represents the lowest energy level
at which loss of compactness may occur. By proving that
$c_{\mathcal{N}_{\lambda}^-}\!<c_*$, we ensure that the weak convergence of
Palais-Smale sequences actually becomes strong in $X$. Furthermore, we also
consider the asymptotic behavior of the weak solution for our main problem when
$\lambda\!\to\! +\infty$.

To summarize, the main contributions of the present paper can be described as
follows: \begin{enumerate}
\item We establish the existence of a nontrivial weak solution for problem
\eqref{edu0123} via the minimization method over the Nehari manifold. We show
that the Nehari manifold reduces to the component $\mathcal{N}_{\lambda}^-$\!,
on which the energy functional is coercive and attains its global minimum.
This allows us to obtain a solution with minimal energy, which coincides with
the Nehari minimizer.

\item We provide precise estimates on the energy level $c_{\mathcal{N}_\lambda^-}$
that allow us to overcome the lack of compactness caused by the critical term.
More specifically, we prove that $c_{\mathcal{N}_\lambda^-} \!< c_*$ for
sufficiently large values of the parameter $\lambda$, where $c_*$ is the
critical threshold below which concentration phenomena cannot occur. This
result is obtained by combining the Concentration Compactness Principle of
Lions with fine estimates on the fibering maps associated with the energy
functional.

\item We establish that the energy functional $J_{\lambda}$ belongs to the class
$C^2(X,\mathbb{R})$ and that its critical points are precisely the weak
solutions of problem \eqref{edu0123}. This regularity of the functional is
essential for the application of the Nehari manifold method and for the
analysis of the second derivative of the functional on the Nehari manifold.

\item We establish a regularity result showing that any weak solution of
problem \eqref{edu0123} belongs to $C_{\mathrm{loc}}^{2,\eta}(\mathbb{R}^{N})$
for some $\eta\!\in\!(0,1)$. This result is obtained by combining the
Brezis-Kato theorem, a bootstrap argument and Schauder estimates, and plays a
fundamental role in the proof of positivity of the weak solution. Indeed, the
Strong Maximum Principle requires that the solution be at least continuous, so
that the set $\{\widetilde{u}_{\lambda}\!=\!0\}$ be well defined and the notion
of interior minimum makes sense.

\item We study the asymptotic behavior of the weak solution when the parameter
$\lambda$ tends to infinity. More specifically, we prove that
$\|\widetilde{u}_{\lambda}\|\!\to\! 0$ as $\lambda\!\to\! +\infty$, which
shows that the solution vanishes in the limit. This result
complements the existing literature on Kirchhoff-type problems with critical
growth and provides valuable information about the structure of the solution
set.
\end{enumerate}

We point out that our results extend and complement several works in the
literature. In \cite{libra12}, the authors studied a related Kirchhoff-type
problem with a subcritical nonlinearity and established the existence of at
least two nontrivial solutions using the Nehari manifold method combined with
the nonlinear Rayleigh quotient method. However, their approach does not apply
to the critical case considered here, since the presence of the critical term
introduces additional difficulties related to the lack of compactness. In
\cite{ascro12}, the authors considered a Kirchhoff-type problem with critical
growth and established the existence of positive solutions using a truncation
argument. Our approach differs from theirs in that we use the Nehari manifold
method combined with the Concentration Compactness Principle, which allows us
to obtain a more precise description of the energy levels and to establish
the asymptotic behavior of the solution. Furthermore, our regularity result
complements the existing literature by showing that any weak solution belongs
to the local Hölder space of second order, which is essential for the proof
of positivity. We also mention that our results are related to those obtained
in \cite{dei01, dei023} for Kirchhoff-type problems with critical growth,
although our assumptions on the potential and the weight function are different
and our approach is based on a different variational technique.

For the sake of clarity, we summarize in Table \ref{tab:comparison} the main
differences between the present work and the previous results available in the
literature. We emphasize that, to the best of our knowledge, this is the first
work to address the specific class of Kirchhoff-type problems with critical
growth considered here, using the Nehari manifold method combined with the
Concentration Compactness Principle in the whole space $\mathbb{R}^N$ with
$N\!\geq 3$.

\begin{table}[H]
\centering
\fontsize{9}{10}\selectfont
\renewcommand{\arraystretch}{1.15}
\setlength{\tabcolsep}{1.2pt}

\begin{tabular}{|
>{\raggedright\arraybackslash}p{1.69cm}|
>{\raggedright\arraybackslash}p{4.15cm}|
>{\raggedright\arraybackslash}p{1.61cm}|
>{\raggedright\arraybackslash}p{4.15cm}|
>{\raggedright\arraybackslash}p{2.05cm}|
>{\raggedright\arraybackslash}p{2.45cm}|}
\hline

\rowcolor[HTML]{C0C0C0}
\textbf{Reference}
& \textbf{Nonlinearity}
& \textbf{Growth}
& \textbf{Hypotheses}
& \textbf{Method}
& \textbf{Results} \\
\hline

\cite{libra12}
& \mbox{$\lambda a(x)|u|^{q-2}u - \theta b(x)|u|^{p-2}u$}
& Subcritical
& $V$ coercive and \mbox{$a,b\!\in\! L^\infty$}
& Nehari + Rayleigh quotient
& Two solutions; ground state and nonexistence \\
\hline

\cite{ascro12}
& \mbox{$\lambda a(x)|u|^{q-2}u + |u|^{2^*\!-2}u$}
& Critical
& $V$ coercive and \mbox{$a\!\in\! L^\infty$}
& Truncation + Rayleigh quotient
& Positive solutions \\
\hline

\cite{dei01}
& \mbox{$f(x,u)$}
& Critical
& $V$ coercive
& Variational methods
& Two positive solutions \\
\hline

\cite{dei023}
& \mbox{$f(x,u)$}
& Critical (high dim.)
& $V$ coercive
& Variational + Linking
& Two positive solutions \\
\hline

\rowcolor[HTML]{E8F4E8}
\textbf{Present work}
& \mbox{$\lambda a(x)|u|^{q-2}u + |u|^{2^*\!-2}u$}
& Critical
& $V$ coercive (Bartsch-Wang);
  \mbox{$a\!\in\! L^\infty\cap L^{\frac{2^*}{2^*\!-q}}$} and
  \mbox{$a,V\!\in\! C^{0,\theta}_{\mathrm{loc}}$}
& Nehari + Concentration Compactness
& Existence; regularity; positivity and asymptotic behavior \\
\hline

\end{tabular}

\caption{Comparison between the present work and previous results on Kirchhoff-type problems with critical growth.}
\label{tab:comparison}
\end{table}

We conclude this section by explaining the choice of the Nehari manifold method
as the main variational tool in this paper. The Nehari manifold method is a
powerful technique for studying the existence of nontrivial solutions for
nonlinear elliptic problems, particularly when the energy functional is not
coercive on the whole space. The main idea is to restrict the energy functional
to a natural constraint set, namely the Nehari manifold, on which the energy
functional is coercive and attains its global minimum. This approach has been
successfully applied to a wide class of problems, including Kirchhoff-type
equations, problems with critical growth, and problems with concave-convex
nonlinearities. In our case, the Nehari manifold method is particularly
well-suited because it allows us to handle the nonlocal character of the
Kirchhoff operator and the lack of compactness caused by the critical term.
Moreover, the decomposition of the Nehari manifold into its components provides
valuable information about the structure of the solution set and allows us to
establish the existence of a nontrivial solution with minimal energy. We refer
the interested reader to \cite{nehari212, nehari121, brown2007} for further
details on the Nehari manifold method and its applications.

\section{Functional setting and hypotheses}

The main objective of this section is to present the assumptions and the
functional setting related to problem (\ref{edu0123}). These results are
essential to ensure that problem (\ref{edu0123}) admits at least one nontrivial
weak solution, which will be obtained by means of the minimization method over
the Nehari manifold, as established in classical works in the literature (see
\cite{nehari212,nehari121}). For this purpose, we assume, throughout the paper,
the following hypotheses:

\begin{itemize}
\item[\textit{($M_0$)}] The function $m\!:\mathbb{R}^+\! \rightarrow \mathbb{R}^+$
is given by $m(t)=\alpha_1+\alpha_2 t^{\sigma}$ for all $t\!\in\! \mathbb{R}^+\!$,
where $\alpha_1, \alpha_2>0$ and
\begin{center}
$0<\sigma < \displaystyle\frac{2}{N-2}$;
\end{center}
\item[\textit{($A_0$)}] $2<2(\sigma +1)<q<2^*$;
\item[\textit{($B_0$)}] The function $a\!:\mathbb{R}^N\! \rightarrow \mathbb{R}$
satisfies $a\!\in\!L^{\infty}(\mathbb{R}^N)$ with $a(x)\!> 0$ almost everywhere
in $\mathbb{R}^N$;
\item[\textit{($B_1$)}] The function \( a\!:\mathbb{R}^N\! \to \mathbb{R} \)
satisfies $$a(x)^{\frac{2^*}{2^*\!-q}} \!\in\! L^1(\mathbb{R}^N).$$
Moreover, $a\!\in\! C_{\text{loc}}^{0,\theta}(\mathbb{R}^{N})$ for some
$\theta\!\in\! (0,1)$.
\end{itemize}

\noindent Now, in order to ensure compactness results, we assume the following
conditions on the potential $V$, as established in \cite{kaduet}:

\begin{itemize}
\item[\textit{($V_1$)}] The potential $V\!:\mathbb{R}^N \!\rightarrow \mathbb{R}$
satisfies $V\!\in\! L^\infty_{\text{loc}}(\mathbb{R}^N)$ and there exists a
constant $\mathcal{V}_0 > 0$ such that
\begin{center}
$V(x)\!\geq \mathcal{V}_0, \ \forall\, x \!\in\!\mathbb{R}^N$;
\end{center}
\item[\textit{($V_2$)}] For each $M > 0$, it follows that
\[ |\{x\!\in\!\mathbb{R}^N\!\!: V(x)\!\leq M\}| <\! +\infty.\]
Furthermore, $V\!\in\! C_{\text{loc}}^{0,\theta}(\mathbb{R}^{N})$ for some
$\theta\!\in\! (0,1)$.
\end{itemize}

Here, we present the functional setting of problem (\ref{edu0123}), based on
some ideas developed in \cite{eduardo}, considering the case $q>2(\sigma+1)$.
We first define our working space as follows:
$$X :=\left\{u\!\in\! H^1(\mathbb{R}^N)\!: \!\displaystyle\int_{\mathbb{R}^N}\!
V(x)u^2 dx<\!+\infty \right\}\!.$$
In view of the definition of $X$, we consider the following inner product,
endowed with the corresponding norm:
\begin{equation}\label{1ahye6643}
\langle u, \varphi\rangle := \!\displaystyle\int_{\mathbb{R}^N} \!
\left[\alpha_1\nabla u \nabla\varphi +V(x)u\varphi \right]\!dx
\ \ \ \hbox{and}\ \ \
\|u\|^2:=\! \displaystyle\int_{\mathbb{R}^N} \!\left[ \alpha_1 |\nabla u|^2
\!+V(x) u^2 \right]\!dx,\ \forall\, u,\varphi\!\in\! X.
\end{equation}
Notice also that $(X, \|\cdot\|)$ is a Hilbert space. The inner product defined
in \eqref{1ahye6643} is naturally associated with the nonlocal operator in
problem (\ref{edu0123}), and the presence of the potential $V(x)$ in the norm
is essential to overcome the lack of compactness in the whole space
$\mathbb{R}^N$. Indeed, under hypothesis \textit{($V_1$)}, the embedding
$X\!\hookrightarrow\! L^2(\mathbb{R}^N)$ is continuous, and under hypothesis
\textit{($V_2$)}, the embedding $X\!\hookrightarrow\! L^r(\mathbb{R}^N)$ is
compact for each $r\!\in\![2,2^*)$, as we shall prove later.

At this stage, we consider $\mathcal{S}>0$ as the best constant of the Sobolev
continuous embedding $X\! \hookrightarrow\!L^{2^*}\!(\mathbb{R}^N)$ which is
given by
\begin{equation}\nonumber
0<\mathcal{S}:=\!\displaystyle\inf_{u\in X\backslash\{0\}}\!
\dfrac{\|u\|^2}{\|u\|_{2^*}^{2}}.
\end{equation}
Consequently, we have
$$\|u\|_{2^*}\!\leq\displaystyle \mathcal{S}^{-\frac{1}{2}} \|u\|,\
\forall\, u\!\in\! X\backslash\{0\}.$$
Moreover, we know that the space $\mathcal{D}^{1,2}(\mathbb{R}^N)$ (for
$N \geq 3$) is defined as:
\begin{equation*}
\mathcal{D}^{1,2}(\mathbb{R}^N):=\!\left\{ u\!\in \!L^{2^*}\!(\mathbb{R}^N)\!:
\dfrac{\partial u}{\partial x_i}\!\in\! L^{2}(\mathbb{R}^N),\, \hbox{with}\
i=1,2,\ldots, N \right\}\!.
\end{equation*}
Note that the space $\mathcal{D}^{1,2}(\mathbb{R}^N)$ is a Hilbert space endowed
with the inner product and the induced norm:
$$\langle u, \varphi\rangle_{2}  :=\!\displaystyle\int_{\mathbb{R}^N}\!\nabla u
\nabla\varphi dx \ \ \ \hbox{and} \ \ \ \|\nabla u\|_{2}^2 :=
\displaystyle\int_{\mathbb{R}^N}\! |\nabla u|^2 dx, \ \forall\, u,\varphi\!
\in\! \mathcal{D}^{1,2}(\mathbb{R}^N).$$
Thus, we consider a new constant, denoted by $\mathcal{S}_{2}>0$, which is
obtained from the continuous Sobolev embedding
$\mathcal{D}^{1,2}(\mathbb{R}^N) \!\hookrightarrow\! L^{2^*}\!(\mathbb{R}^N)$,
such that
\begin{equation}\nonumber
0<\mathcal{S}_{2} :=\!\displaystyle\inf_{u\in
\mathcal{D}^{1,2}(\mathbb{R}^N)\backslash\{0\}}\!
\dfrac{\|\nabla u\|_{2}^2}{\|u\|_{2^*}^{2}}.
\end{equation}
Furthermore, we observe that
$$\|u\|_{2^*}\!\leq\displaystyle \mathcal{S}_{2}^{-\frac{1}{2}}
\|\nabla u\|_{2},\ \forall\, u\!\in\!\mathcal{D}^{1,2}(\mathbb{R}^N)
\backslash\{0\}.$$
This theory can be found in \cite{sieus1,willem96}.

\begin{remark}\label{remark:sobolev-constants}
We emphasize that the constants $\mathcal{S}$ and $\mathcal{S}_{2}$ play
different roles in our variational analysis. The constant
\[
\mathcal{S}=\!\displaystyle\inf_{u\in X\backslash\{0\}}\!
\dfrac{\|u\|^2}{\|u\|_{2^*}^{2}}\]
is associated with the continuous embedding
$X\!\hookrightarrow\! L^{2^*}\!(\mathbb{R}^N)$ and will be mainly used in
global estimates involving the norm of the working space $X$. In particular,
it is useful in proving that the energy functional is well defined and in
obtaining estimates on the Nehari manifold. On the other hand, we have
\[
\mathcal{S}_{2} =\!\displaystyle\inf_{u\in
\mathcal{D}^{1,2}(\mathbb{R}^N)\backslash\{0\}}\!
\dfrac{\|\nabla u\|_{2}^2}{\|u\|_{2^*}^{2}}\]
denotes the best constant for the homogeneous Sobolev embedding
$\mathcal{D}^{1,2}(\mathbb{R}^N) \!\hookrightarrow\! L^{2^*}\!(\mathbb{R}^N)$.
This constant naturally appears in the concentration-compactness analysis,
since the concentration masses satisfy
$$\mu_j\!\geq \mathcal{S}_2 \nu_j^{\frac{2}{2^*}}\!.$$
Therefore, $\mathcal{S}_2>0$ is the appropriate Sobolev constant in the
definition of the critical compactness threshold $c_*$. Moreover, since
\[\|u\|^{2}\! =
\alpha_1\|\nabla u\|_2^{2}
+\!\int_{\mathbb{R}^N}\! V(x)u^{2}dx \ge\alpha_1\|\nabla u\|_2^{2},\]
it follows from the definition of $\mathcal{S}_2$ that
\[
\|u\|^{2} \!\ge
\alpha_1 \mathcal{S}_2 \|u\|_{2^*}^{2},
\]
where $\alpha_1>0$. As a consequence, by taking the infimum over
$u\!\in\! X\backslash\{0\}$ in the last inequality, we obtain
\[
\mathcal{S}\geq \alpha_1 \mathcal{S}_2.
\]
This inequality will be useful in the sequel, in particular in the estimates
on the Nehari manifold and in the proof of the compactness of Palais-Smale
sequences.
\end{remark}

In the following table, we present some examples of the Kirchhoff function $m$
that satisfy hypothesis \textit{($M_0$)}. These examples illustrate the range
of possible values of the parameters $\sigma$, $q$ and $N$ for which our main
results apply.

\begin{table}[H]
\centering
\begin{tabular}{|c|c|c|c|}
\hline
\rowcolor[HTML]{C0C0C0}
\multicolumn{1}{|c|}{\cellcolor[HTML]{C0C0C0}{\color[HTML]{000000}
\textbf{Kirchhoff function $m$}}} &
\multicolumn{1}{c|}{\cellcolor[HTML]{C0C0C0}{\color[HTML]{000000}
\textbf{Value of $\sigma$}}} &
\multicolumn{1}{c|}{\cellcolor[HTML]{C0C0C0}{\color[HTML]{000000}
\textbf{Value of $q$}}} &
\multicolumn{1}{c|}{\cellcolor[HTML]{C0C0C0}{\color[HTML]{000000}
\textbf{Dimension $N$}}} \\ \hline
 \!\!\!\,$m(t)= \alpha_1 +\alpha_2\!\, \sqrt[8]{t}$  &  \, \,\!\!\!$
\sigma=\frac{1}{8}$       &  \, \!\!$q>\frac{9}{4}$    & $3\leq N<18$
\\ \hline
$m(t)= \alpha_1 +\alpha_2 \sqrt{t}$ \,  & $\sigma=\frac{1}{2}$       &
$q>3$    & $3\leq N<6$ \  \\ \hline
\!$m(t)= \alpha_1 +\alpha_2 t$ \ \ \ \ & \!$\sigma=1$        & $q>4$    &
$N\!=3$   \\ \hline
$m(t)= \alpha_1 +\alpha_2 t^\theta$ \ \ \   & \!$\sigma=\theta$    &
$q>2\theta+2$  & $3\leq N\!<\! (2\theta+2) \theta^{-1}\!,\ \hbox{with}\
\theta > 0$    \\ \hline
\end{tabular}
\caption{Examples of the Kirchhoff function $m(t)=\alpha_1+\alpha_2 t^{\sigma}$
for all $t\!\in\! \mathbb{R}^+$ and $\alpha_1, \alpha_2>0$.}
    \label{tab0145}
\end{table}

\begin{exm}\label{4848ruw}
Let $a\!:\mathbb{R}^N\!\! \to \mathbb{R}$ be the function defined by
$$a(x)=\dfrac{1}{\left(1+|x|^2\right)^{\beta}},$$
for all $x\!\in\!\mathbb{R}^N$\! with $\beta>\frac{N(2^*\!-q)}{2^*2}>0$. Then,
the function $a(x)$ satisfies the hypotheses \textit{($B_0$)} and
\textit{($B_1$)}. Indeed, note that:
\begin{enumerate}
\item $a(x)\!\in\! L^{\infty}(\mathbb{R}^N)$ provided that $\beta>0$;
\item $a(x)^{\frac{2^*}{2^*\!-q}}\!=\! \left(1+|x|^2\right)^{-\frac{2^*\!\beta}
{2^*\!-q}}\!\in \!L^1(\mathbb{R}^N)$, because by the Coarea Theorem
\cite[Appendix $C$]{evans} together with the fact that
$\beta>\frac{N(2^*\!-q)}{2^*2}$, $\omega\geq 0$ and $\omega^2 + 1 \geq \omega^2$,
we get
\begin{eqnarray}\nonumber
\displaystyle \int_{\mathbb{R}^N}\! a(x)^{\frac{2^*}{2^*\!-q}} dx \!\!\!\!\!
&=&\!\!\!\!\!  \displaystyle \int_{\mathbb{R}^N}\!
\dfrac{1}{\left(1+|x|^2\right)^{\frac{2^*\! \beta}{2^*\!-q}}} dx \\ \nonumber
&=&\!\!\!\!\! \mathcal{C}_N\! \displaystyle \int_{0}^{1}\!
\dfrac{\omega^{N-1}}{(1+\omega^2)^{\frac{2^*\!\beta}{2^*\!-q}}}d\omega
+\mathcal{C}_N\!\lim_{z\rightarrow +\infty}\! \displaystyle \int_{1}^{z}\!
\dfrac{\omega^{N-1}}{(1+\omega^2)^{\frac{2^*\!\beta}{2^*\!-q}}}d\omega
\\ \nonumber &\leq&\!\!\!\!\! \mathcal{C}_N\! \displaystyle \int_{0}^{1}\!
\dfrac{1}{(1+\omega^2)^{\frac{2^*\!\beta}{2^*\!-q}}}d\omega+ \mathcal{C}_N\!
\lim_{z\rightarrow +\infty}\! \displaystyle \int_{1}^{z}\!
\omega^{N-1-\frac{2^* 2\beta}{2^*\!-q}} d\omega \\ \nonumber
&\leq&\!\!\!\!\! \mathcal{C}_N\!  + \mathcal{C}_N\! \lim_{z\rightarrow +\infty}
\dfrac{z^{N-\frac{2^* 2\beta}{2^*\!-q}}}{N-\frac{2^* 2\beta}{2^*\!-q}}-
\dfrac{\mathcal{C}_N}{N-\frac{2^* 2\beta}{2^*\!-q}}<\! +\infty,
\end{eqnarray}
where $\mathcal{C}_N$ is a positive constant that does not depend on $\omega$
and $x$. See the figure below.
\begin{figure}[h]
\begin{minipage}[b]{0.483\linewidth}
\includegraphics[width=\linewidth]{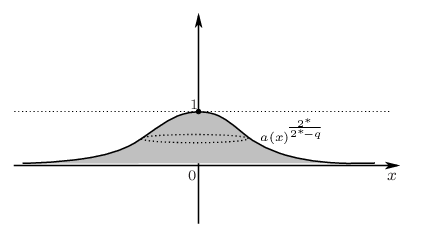}
\centering
\end{minipage}
\caption{Possible graph of the function $a(x)^{\frac{2^*}{2^*\!-q}}$\!.}
\label{eduimport122}
\end{figure}
\end{enumerate}
\end{exm}

We consider the hypotheses \textit{($V_1$)} and \textit{($V_2$)}, introduced in
the work \cite{kaduet} by T. Bartsch and Z. Wang, we obtain the following
example.

\begin{exm}
We consider the coercive potential $V\!:\mathbb{R}^N\!\!\to \mathbb{R}$ given by
$V(x) = |x|^2+1$. We note that $V(x)\!\geq\! \mathcal{V}_0=1$. As a consequence,
fixed $M > 0$, we have $$V(x) = |x|^2+1\!\leq\! M$$ if and only if
$|x| \!\leq\!  \sqrt{M-1}$. This implies that
$|\{x\!\in\!\mathbb{R}^N\!\!: V(x)\!\leq M\}|\!<\! +\infty$. It follows that the
potential $V$ satisfies \textit{($V_1$)} and \textit{($V_2$)}. More generally,
any potential of the form $V(x) = (1+|x|^2)^\alpha$ with $\alpha>0$ satisfies
hypotheses \textit{($V_1$)} and \textit{($V_2$)}.
\end{exm}

\section{Variational framework and the Nehari manifold}
The purpose of this section is to introduce the variational framework associated
with problem (\ref{edu0123}). More precisely, we define the energy functional
$J_{\lambda}$ associated with the problem, introduce the notion of weak solution,
and define the Nehari manifold $\mathcal{N}_{\lambda}$, which will be the main
tool in our variational analysis.

By means of variational techniques, we define the energy functional
$J_{\lambda}\!: X\!\to \mathbb{R}$ associated with problem (\ref{edu0123}) as
follows:
\begin{eqnarray}\label{ryt76}
J_{\lambda}(u)=\dfrac{1}{2}\|u\|^2 \!
+\dfrac{\alpha_2}{2(\sigma +1)}\|\nabla u\|_{2}^{2(\sigma+1)}\!
-\dfrac{\lambda}{q}\!\displaystyle\int_{\mathbb{R}^N}\! a(x)|u|^qdx
-\dfrac{1}{2^*}\!\displaystyle\int_{\mathbb{R}^N}\! |u|^{2^*}\!dx,\
\forall\, u\!\in\! X.
\end{eqnarray}
From (\ref{ryt76}), we obtain
$$J'_{\lambda}(u)\varphi =\! \langle u,\varphi \rangle + \alpha_2
\langle \nabla u, \nabla\varphi \rangle_2\!\left(\displaystyle\int_{\mathbb{R}^N}\!
|\nabla u|^2dx\! \right)^{\!\!\sigma} \!- \lambda\!\displaystyle\int_{\mathbb{R}^N}
\! a(x)|u|^{q-2} u\varphi dx -\! \displaystyle\int_{\mathbb{R}^N} \!
|u|^{2^*\!-2}u\varphi dx,\ \forall\, u,\varphi\!\in\!X.$$
According to our hypotheses, a function $u\!\in\! X$ is a critical point for the
energy functional $J_{\lambda}$ if and only if $u\!\in\! X$ is a weak solution
to problem (\ref{edu0123}). In other words, the function $u\!\in\! X$ satisfies
the following definition.

\begin{definition}\label{wuwysuqjs12}
We say that $u\!\in\! X$ is a weak solution to problem (\ref{edu0123}) if and
only if
\begin{center}
$\langle u,\varphi \rangle + \alpha_2\langle \nabla u, \nabla\varphi \rangle_2\!
\left(\displaystyle\int_{\mathbb{R}^N}\! |\nabla u|^2dx\! \right)^{\!\!\sigma}
\!- \lambda\!\displaystyle\int_{\mathbb{R}^N} \! a(x)|u|^{q-2} u\varphi dx - \!
\displaystyle\int_{\mathbb{R}^N} \!  |u|^{2^*\!-2}u\varphi dx=0,\
\forall\, \varphi\!\in\! X.$
\end{center}
\end{definition}

It is important to emphasize that the energy functional $J_{\lambda}$ belongs
to $C^2(X, \mathbb{R})$ for all $\lambda>0$, where
\begin{equation}\label{qua758a12}
J'_{\lambda}(u)u=\|u\|^2 \!+\alpha_2 \|\nabla u\|_2^{2(\sigma +1)}\!
-\lambda\|u\|_{q,a}^{q} -  \|u\|_{2^*}^{2^*},\ \forall\, u\!\in\! X,
\end{equation}
and
\begin{equation}\label{fruts1}
J''_{\lambda}(u)(u, u)=\|u\|^2 \!+\alpha_2 (2\sigma+1)\|\nabla u\|_2^{2(\sigma +1)}\!
-\lambda(q-1)\|u\|_{q,a}^{q} -(2^*\!-1)\|u\|_{2^*}^{2^*},\ \forall\, u\!\in\! X,
\end{equation}
with
\begin{center}
$\|u\|_{q,a}^{q}:=\!\displaystyle\int_{\mathbb{R}^N}\! a(x) |u|^qdx$ \ \ and \ \
$\|u\|_{2^*}^{2^*}\!:=\!\displaystyle\int_{\mathbb{R}^N}\!   |u|^{2^*}\!dx$,\,
$\forall\, u\!\in\! X$.
\end{center}
The regularity of the functional $J_{\lambda}$ in $C^2(X,\mathbb{R})$ is
essential for the application of the Nehari manifold method. In particular,
the second derivative $J''_{\lambda}$ will be used to characterize the
components of the Nehari manifold and to establish that the energy functional
is coercive on $\mathcal{N}_{\lambda}^-$.

Following the ideas developed in the works \cite{nehari212, nehari121}, we
define the Nehari manifold associated with problem (\ref{edu0123}) as follows:
\begin{eqnarray}\label{aoeridja}
\mathcal{N}_{\lambda}=  \{u\!\in\! X\backslash \{0\}\!: J'_{\lambda}(u)u=0\}
= \left\{ u\!\in\! X\backslash \{0\}\!: \|u\|^2\! + \alpha_2\|\nabla u\|_2^{2(\sigma +1)}\!-
\lambda \|u\|_{q,a}^{q}- \|u\|_{2^*}^{2^*}\! =0 \right\}\!.
\end{eqnarray}
The Nehari manifold is a natural constraint set for the energy functional
$J_{\lambda}$, in the sense that any critical point of $J_{\lambda}$ restricted
to $\mathcal{N}_{\lambda}$ is a critical point of $J_{\lambda}$ in the whole
space $X$. Moreover, on $\mathcal{N}_{\lambda}$ the energy functional becomes
coercive, which is essential for obtaining the existence of a minimizer.

\noindent Hence, the Nehari manifold $\mathcal{N}_{\lambda}$ is represented by:
$\mathcal{N}_{\lambda}\!:= \mathcal{N}_{\lambda}^- \cup\, \mathcal{N}_{\lambda}^+
\cup\, \mathcal{N}_{\lambda}^0$, where
\begin{eqnarray*}
\mathcal{N}_{\lambda}^- \!\!\!\!\! &:=& \!\!\!\!\! \{u\!\in\!\mathcal{N}_{\lambda}\!:
J'_{\lambda}(u)u=0\ \hbox{and}\ J''_{\lambda}(u)(u, u)<0\};\\
\mathcal{N}_{\lambda}^+ \!\!\!\!\! &:=& \!\!\!\!\! \{u\!\in\!\mathcal{N}_{\lambda}\!:
J'_{\lambda}(u)u=0\ \hbox{and}\ J''_{\lambda}(u)(u, u)>0\};\\
\mathcal{N}_{\lambda}^0 \!\!\!\!\! &:=& \!\!\!\!\!\{u\!\in\!\mathcal{N}_{\lambda}\!:
J'_{\lambda}(u)u=0\ \hbox{and}\ J''_{\lambda}(u)(u, u)=0\}.
\end{eqnarray*}
Therefore, by using (\ref{qua758a12}) and (\ref{fruts1}) and the fact that
$u\!\in\! \mathcal{N}_{\lambda}$, we have
\begin{eqnarray}\nonumber
 J''_{\lambda}(u)(u, u)\!\!\!\!\!&=&\!\!\!\!\!(2-2^*)\|u\|^2\!+ \alpha_2
(2(\sigma+1)-2^*)\|\nabla u\|_2^{2(\sigma +1)}\!+\lambda(2^*\!-q)\|u\|_{q,a}^{q},
\\ \label{1ajeu754}
 J''_{\lambda}(u)(u, u)\!\!\!\!\! &=&\!\!\!\!\!-(q-2)\|u\|^2\!- \alpha_2
(q-2(\sigma+1))\|\nabla u\|_2^{2(\sigma +1)}\!- (2^*\!-q)\|u\|_{2^*}^{2^*},
\\  \label{rufyr5765}
J''_{\lambda}(u)(u, u)\!\!\!\!\! &=&\!\!\!\!\! -2\sigma \|u\|^2\!
-\lambda(q-2(\sigma+1))\|u\|_{q,a}^{q} -   (2^*\!-2(\sigma+1))\|u\|_{2^*}^{2^*}.
\end{eqnarray}

The decomposition of the Nehari manifold into the components
$\mathcal{N}_{\lambda}^-$, $\mathcal{N}_{\lambda}^+$ and $\mathcal{N}_{\lambda}^0$
is standard in the literature and plays a fundamental role in our analysis. In
Section 5, we will prove that the components $\mathcal{N}_{\lambda}^+$ and
$\mathcal{N}_{\lambda}^0$ are empty, so that the Nehari manifold reduces
entirely to the component $\mathcal{N}_{\lambda}^-$.

\section{The Main results}

This section is devoted to presenting the main results of this work. Under the
assumptions considered, our first theorem establishes an existence result of
nontrivial solutions for problem \eqref{edu0123}, for certain values of
$\lambda>0$.

\begin{theorem}\label{001impor}
\!\textbf{(Existence of a nontrivial solution)} Suppose that ($M_0$), ($A_0$),
($B_0$), ($B_1$), ($V_1$), ($V_2$) and $\lambda>0$ hold. Then, there exists
$\lambda^{*}\!>0$ such that, for every $\lambda>\lambda^{*}$\!, problem
(\ref{edu0123}) admits a nontrivial weak solution
\( \widetilde{u}_\lambda\!\in\! \mathcal{N}_{\lambda}\), which is a minimizer
of $J_\lambda$ on $\mathcal{N}_{\lambda}^-$ and satisfies
\( c_{\mathcal{N}_{\lambda}^{-}}\!= J_{\lambda}(\widetilde{u}_\lambda) \)
with \( J_{\lambda}(\widetilde{u}_\lambda) > 0 \). Furthermore, under the
Hölder continuity assumptions already included in ($B_1$) and ($V_2$), we
obtain $\widetilde{u}_{\lambda} \!\in\! C_{\mathrm{loc}}^{2,\eta}(\mathbb{R}^{N})$
for some $\eta\!\in\!(0,1)$. Consequently, the solution $\widetilde{u}_\lambda$
is strictly positive in $\mathbb{R}^{N}$\!.
\end{theorem}

The next theorem describes the asymptotic behavior of the solution
\(\widetilde{u}_\lambda\) obtained in Theorem \ref{001impor}. More specifically,
we obtain the following result.

\begin{theorem}\label{regularid0123}
\!\textbf{(Asymptotic behavior of the solution)} Suppose that ($M_0$), ($A_0$),
($B_0$), ($B_1$), ($V_1$), ($V_2$) and $\lambda>\lambda^*>0$ hold. Assume that
$\widetilde{u}_\lambda\!\in\!X$ is a weak solution of problem (\ref{edu0123}).
Then, $\|\widetilde{u}_{\lambda}\|\! \to 0$ as $\lambda\!\to\! +\infty$.
\end{theorem}

\begin{remark}\label{remark:novelty}
We emphasize that Theorem \ref{001impor} is the first result establishing the
existence, regularity and positivity of solutions for the Kirchhoff-type
problem \eqref{edu0123} with critical growth in the whole space
$\mathbb{R}^N$\! ($N\!\geq 3$), using the Nehari manifold method combined with
the Concentration Compactness Principle. Unlike the previous works
\cite{libra12,ascro12,dei01,dei023}, our approach allows us to obtain a more
precise description of the energy levels and to establish the asymptotic
behavior of the solution. Furthermore, the regularity result
$\widetilde{u}_{\lambda}\!\in\! C_{\mathrm{loc}}^{2,\eta}(\mathbb{R}^{N})$
is essential for the proof of positivity and complements the existing
literature on Kirchhoff-type problems with critical growth.
\end{remark}

\begin{remark}\label{remark:kirchhoff-function}
We emphasize that the choice of the Kirchhoff function
$m(t)=\alpha_1+\alpha_2 t^{\sigma}$ is motivated by the physical model
\eqref{disue74}, where the coefficient of the Laplacian depends on the
total energy of the system. The parameter $\sigma$ measures the strength of
the nonlocal effect: when $\sigma=0$, the problem reduces to the classical
local elliptic problem, while for $\sigma>0$ the nonlocal character becomes
more pronounced. The condition $0<\sigma<\frac{2}{N-2}$ ensures that the
nonlocal term is compatible with the critical Sobolev growth and allows us
to apply the Concentration Compactness Principle. We refer the interested
reader to \cite{rodules,pucci2016} for further details on the physical
motivation and mathematical properties of Kirchhoff-type problems.
\end{remark}

\begin{remark}\label{remark:cs-reduces-local}
We emphasize that the critical threshold
\[
c_* = \dfrac{1}{N}(\alpha_1 \mathcal{S}_2)^{\frac{N}{2}}
\!+\! \left(\dfrac{2^*\!-2(\sigma+1)}{2^*2(\sigma+1)}\right)
\alpha_2^{\frac{2^*}{2^*\!-2(\sigma+1)}}
\mathcal{S}_2^{\frac{2^*\!(\sigma+1)}{2^*\!-2(\sigma+1)}}
\]
is a natural generalization of the classical compactness level to the
nonlocal Kirchhoff setting. Indeed, in the local case, which corresponds
formally to taking $\alpha_2=0$ and $\sigma=0$, we recover
\[
c_* = \dfrac{1}{N}(\alpha_1 \mathcal{S}_2)^{\frac{N}{2}}\!,
\]
which is precisely the classical threshold appearing in the Brezis-Nirenberg
problem and in the study of local elliptic equations with critical Sobolev
growth (see \cite{brezis1983,benci90}). This observation shows that our
result is consistent with the classical theory and that the presence of the
nonlocal term, measured by $\alpha_2$ and $\sigma$, introduces an additional
contribution to the compactness arguments, whose form is given by the
competition between the nonlocal coefficient and the critical nonlinearity.
\end{remark}

\begin{remark}\label{remark:comparison-kale}
We point out that, in \cite{kale}, the author established the existence of a
positive solution for a Kirchhoff problem with critical growth via a
truncation argument. Our approach differs from theirs in that we use the
Nehari manifold method combined with the Concentration Compactness Principle,
which allows us to obtain a more precise description of the energy levels and
to establish the asymptotic behavior of the solution. Furthermore, our
regularity result complements the existing literature by showing that any
weak solution belongs to the local Hölder space of second order, which is
essential for the proof of positivity.
\end{remark}

\begin{remark}\label{remark:comparison-ascro12}
Notice also that our approach is substantially different from the
truncation argument used in \cite{ascro12,kale}. In those works, the authors
first study a truncated problem and then prove, via a priori estimates, that
the solution of the truncated problem solves the original Kirchhoff problem,
provided its Sobolev norm is suitably controlled. This requires additional
restrictions on the dimension $N$ and on the parameters. In the present work, we
combine the Nehari manifold method with the Concentration Compactness
Principle of Lions \cite{lions1985}, formulated in terms of Radon measures,
which allows us to handle the nonlocal term directly and to consider
Kirchhoff functions $m(t)=\alpha_1+\alpha_2 t^{\sigma}$ with
$0<\sigma<\frac{2}{N-2}$, for every dimension $N\!\geq 3$, without any further
restriction on $N$ whenever the parameter $\lambda > 0$ is large enough.
Furthermore, we consider the whole space $\mathbb{R}^N$ instead of the bounded
and smooth domains where compactness results are well understood.
\end{remark}

We conclude this section by mentioning some possible directions for
future research. First, it would be interesting to investigate the multiplicity
of solutions for the problem considered here, in particular whether there exist
multiple nontrivial solutions for suitable ranges of the parameter. Second, one
could consider the case where the Kirchhoff function is more general, for instance,
when it is not necessarily of power type or when it satisfies different growth
conditions. Third, it would be natural to study the concentration behavior of the
solutions when the parameter tends to infinity, in particular whether the solutions
concentrate at points where the potential or the weight function achieve their
extrema. Fourth, one could consider the case where the nonlinearity involves a
more general critical term, for instance, a term with variable exponent or a term
with logarithmic perturbation. Finally, it would be interesting to investigate
the existence of sign-changing solutions and to study their nodal properties.
These questions are currently under investigation and will be addressed in future
work.

This work is organized as follows. In Section 5 we consider the fundamental
properties of the Nehari manifold. We analyze the fibering maps associated with
the energy functional, prove that the Nehari manifold decomposes into a single
component on which the energy functional is coercive, and establish a minimax
characterization of the Nehari minimization level. In Section 6 we prove the
existence of a Palais-Smale sequence at the level associated with the Nehari
minimizer, using the Ekeland Variational Principle, and we obtain uniform
estimates that are essential for the compactness analysis. In Section 7 we
establish the existence of a weak solution. We prove that the energy level
lies below the critical threshold, which allows us to recover compactness by
means of the Concentration Compactness Principle, and we complete the proofs
of the main theorems, including the regularity, positivity, and asymptotic
behavior of the solution.

\subsection{Notation} In this paper, we use the following notations:
\begin{itemize}
\item The usual norm in $L^{\infty}(\mathbb{R}^N)$ is denoted by $\|\cdot\|_{\infty}$.
\item $C$, $C_1$, $\mathcal{C}$, $\mathcal{C}_1$, $\mathcal{C}_2$, $\ldots$ denote positive constants (possibly different) whose exact values are irrelevant.
\item $B_R(x_0)$ or $B(x_0, R)$ is the open ball in $\mathbb{R}^N$ centered at $x_0\!\in\! \mathbb{R}^N$ with radius $R>0$.
\item $B_R^c(0)$ or $B^c(0,R)$ is the complement of the open ball in $\mathbb{R}^N$ centered at the origin with radius $R>0$.
\item $o_k(1)$ denotes a sequence which converges to zero as $k\!\rightarrow\!+\infty$.
\item $a.e.$ in $\mathbb{R}^N$ denotes almost everywhere in $\mathbb{R}^N$.
\item $\Leftrightarrow$ means that \textit{if and only if}.
\item $\rightarrow$ and $\rightharpoonup$ denote strong and weak convergence in Banach space, respectively.
\item The Lebesgue measure for any measurable $\mathcal{A}$ is denoted by $|\mathcal{A}|$.
\item $\|u\|_{p}$ denotes the usual norm in $L^{p}(\mathbb{R}^N)$, for $p\!\in\![1,+\infty]$.
\item $\|u\|_{q,a}$ denotes the weighted norm in $L^{q}(\mathbb{R}^N, a(x)dx)$, defined by
\[
\|u\|_{q,a}^{q}:=\!\displaystyle\int_{\mathbb{R}^N}\! a(x)|u|^{q}dx,
\]
where $a$ is the weight function and $q\!\in\!(2,2^*)$.
\item $\|u\|_{2^*}$ denotes the norm in $L^{2^*}\!(\mathbb{R}^N)$, defined by
\[
\|u\|_{2^*}^{2^*}:=\!\displaystyle\int_{\mathbb{R}^N}\! |u|^{2^*}dx.
\]
\item $\|u\|$ denotes the norm in the working space $X$, defined by
\[
\|u\|^{2}:=\!\displaystyle\int_{\mathbb{R}^N}\! \left[\alpha_1|\nabla u|^2+V(x)u^2\right]\!dx.
\]
\item $\|\nabla u\|_{2}$ denotes the norm of the gradient in $L^{2}(\mathbb{R}^N)$, defined by
\[
\|\nabla u\|_{2}^{2}:=\!\displaystyle\int_{\mathbb{R}^N}\! |\nabla u|^2dx.
\]
\end{itemize}
\section{Fundamental Properties of the Nehari Manifold}

The purpose of this section is to discuss the fundamental properties of the Nehari manifold $\mathcal{N}_{\lambda}$. To this end, we examine the fibers of the energy functional $J_{\lambda}$ associated with problem (\ref{edu0123}).
For this, we introduce an auxiliary function, known as the \textit{fibering maps}, whose definition is given by
\begin{equation}\label{puty12}
\Phi_u(t):=J_{\lambda}(tu)=\dfrac{t^2}{2}\|u\|^2\! +\dfrac{\alpha_2 t^{2(\sigma+1)}}{2(\sigma +1)}  \|\nabla u\|_{2}^{2(\sigma+1)}\!-\dfrac{\lambda t^q}{q}  \|u\|^{q}_{q,a} -\dfrac{t^{2^*}}{2^*}\|u\|^{2^*}_{2^*},\ \forall\,  t>0.
\end{equation}
As a consequence, we obtain the following result.

\begin{proposition}\label{sisi01}
Suppose that ($M_0$), ($A_0$), ($B_0$), ($V_1$), ($V_2$) and $\lambda > 0$ hold. Then, the function $t\mapsto\! \Phi_u(t)$\! satisfies the following properties: $$\lim _{t \rightarrow 0^+}\! \frac{\Phi_u(t)}{t^{2}}>0; \,\,\,\,\,\,  \lim _{t \rightarrow+\infty}\! \frac{\Phi_u(t)}{t^{2^*}}<0; \,\,\,\,\,\, \lim _{t \rightarrow 0^+}\! \frac{\Phi_u'(t)}{t}>0;\,\,\,\,\,\, \lim _{t \rightarrow+\infty}\! \frac{\Phi_u'(t)}{t^{2^*\!-1}}<0;\,\,\,\,\,\, \lim _{t \rightarrow 0^+} \Phi_u''(t)>0;\,\,\,\,\,\, \lim _{t \rightarrow+\infty}\! \frac{\Phi_u''(t)}{t^{2^*\!-2}}<0.
$$
\end{proposition}
\begin{proof}
It follows from (\ref{puty12}) that
$$\lim _{t \rightarrow 0^+}\! \frac{\Phi_u(t)}{t^{2}}=\dfrac{1}{2}\|u\|^2 >0 \,\,\,\,\, \hbox{and} \,\,\,\,\,  \lim _{t \rightarrow+\infty}\! \frac{\Phi_u(t)}{t^{2^*}}=-\dfrac{1}{2^*} \|u\|^{2^*}_{2^*}\!<0,$$
for each $u\!\in\! X\backslash\{0\}$. In what follows, we have
\begin{equation}\label{ahsdhshas}
\Phi_u'(t)=t\|u\|^2\! +\alpha_2 t^{2\sigma+1}  \|\nabla u\|_{2}^{2(\sigma+1)}\!-\lambda t^{q-1}  \|u\|^{q}_{q,a} -  t^{2^*\!-1}\|u\|^{2^*}_{2^*},\, \forall\,  t>0.
\end{equation}
Consequently, we deduce from  (\ref{ahsdhshas}) that
$$\lim _{t \rightarrow 0^+}\! \frac{\Phi_u'(t)}{t}= \|u\|^2>0 \,\,\,\,\, \hbox{and} \,\,\,\,\, \lim _{t \rightarrow+\infty}\! \frac{\Phi_u'(t)}{t^{2^*\!-1}}= - \|u\|^{2^*}_{2^*}\!<0,$$
for each $u\!\in\! X\backslash\{0\}$. Moreover, we also know that \begin{equation}\label{ajuehsha123}
\Phi_u''(t)=\|u\|^2\! +\alpha_2(2\sigma+1) t^{2\sigma}  \|\nabla u\|_{2}^{2(\sigma+1)}\!-\lambda(q-1) t^{q-2}  \|u\|^{q}_{q,a} - (2^*\!-1) t^{2^*\!-2}\|u\|^{2^*}_{2^*},\ \forall\,  t>0.
\end{equation}
The last equation ensures that
$$\lim _{t \rightarrow 0^+} \Phi_u''(t)=\|u\|^2>0\,\,\,\,\, \hbox{and} \,\,\,\,\, \lim _{t \rightarrow+\infty}\! \frac{\Phi_u''(t)}{t^{2^*\!-2}}= -(2^*\! -1)\|u\|^{2^*}_{2^*}\!<0.$$
This completes the proof.
\end{proof}

It follows from \eqref{qua758a12}, \eqref{fruts1}, \eqref{ahsdhshas} and \eqref{ajuehsha123} that
\begin{equation}\nonumber
\Phi_u'(t)= \dfrac{1}{t}\!\left[ \|tu\|^2\! +\alpha_2  \|\nabla (tu)\|_{2}^{2(\sigma+1)}\!-\lambda  \|tu\|^{q}_{q,a} -  \|tu\|^{2^*}_{2^*}\!\right]\!= \dfrac{1}{t} J'_{\lambda}(tu)(tu),
\end{equation}
and
\begin{equation}\nonumber
\Phi_u''(t)=\dfrac{1}{t^2}\!\left[\|tu\|^2\! +\alpha_2(2\sigma+1)\|\nabla (tu)\|_{2}^{2(\sigma+1)}\!-\lambda(q-1) \|tu\|^{q}_{q,a} - (2^*\!-1) \|tu\|^{2^*}_{2^*}\!\right]\!= \dfrac{1}{t^2} J''_{\lambda}(tu)(tu,tu),
\end{equation}
for all $t>0$ and $u\!\in\! X\backslash\{0\}$. This implies that $\Phi'_u(t)\!=\!0$ if and only if $(tu) \!\in\! \mathcal{N}_{\lambda}$ (in particular, $\Phi'_u(1)\!=\!0$ if and only if $u \!\in\! \mathcal{N}_{\lambda}$). In particular, the Nehari manifold is represented by $$\mathcal{N}_{\lambda}\!:=\!\{ u\!\in\! X\backslash\{0\}\!: \Phi'_u(1)=J'_{\lambda}(u)u=0\}.$$
Since $\mathcal{N}_{\lambda}^+\!\cup \mathcal{N}_{\lambda}^0=\emptyset$ (see Lemma \ref{sjeus83822}), we obtain $\mathcal{N}_{\lambda}\!= \mathcal{N}_{\lambda}^-$\!, where
\begin{eqnarray*}
	\mathcal{N}_{\lambda}^-\!\!\!\!\!\!&=&\!\!\!\!\!\!\{u\!\in\!\mathcal{N}_{\lambda}\!: \Phi'_u(1)=J'_{\lambda}(u)u=0\ \hbox{and}\ \Phi''_u(1)=J''_{\lambda}(u)(u, u)<0  \}.
\end{eqnarray*}

\begin{proposition}\label{sisi02}
Suppose that ($M_0$), ($A_0$), ($B_0$), ($V_1$), ($V_2$) and $\lambda > 0$ hold. Then, given $u\!\in\!X\backslash\{0\}$, there exists a unique $t =t_{u}>0$ such that $u_{t_{u}}\!\!\in\! \mathcal{N}_{\lambda}$, that is,
\begin{equation*}
\Phi_u'(t_u) =\left.\frac{d}{d t} J_{\lambda}(tu)\right|_{t=t_u}\!=0.
\end{equation*}
\end{proposition}
\begin{proof} \textbf{(Existence)}
Fix $u\! \in\! X\backslash\{0\}$. By  equation (\ref{ahsdhshas}), we define an auxiliary function $\tilde{\beta}_0\!: (0,+\infty)\! \to \mathbb{R}$ given by \begin{equation}\label{3hvnyr756}
\tilde{\beta}_0(t)
= \alpha_2 t^{2\sigma} \|\nabla u\|_2^{2(\sigma+1)}
\!- \lambda t^{q-2} \|u\|_{q,a}^q
-  t^{2^*\! -2}\|u\|_{2^*}^{2^*}, \ \forall\, t>0.
\end{equation}
We know that $(tu)\!\in\! \mathcal{N}_\lambda$ (that is, $t>0$ is a critical point of $\Phi_u(t)$) if and only if
$t>0$ is the root of the equation: $$\tilde{\beta}_0(t)= \|u\|^2\!.$$ Hence, by using equation (\ref{3hvnyr756}) and hypothesis \textit{($A_0$)}, we find that
\begin{equation}\nonumber
  \begin{cases}
 \displaystyle  \lim_{t \to 0^+} \tilde{\beta}_0(t) = 0, \\
 \displaystyle \lim_{t \to +\infty} \tilde{\beta}_0(t)=\!\lim_{t \to +\infty}t^{2^*\!-2}\! \left[\alpha_2 t^{2(\sigma+1)-2^*}\|\nabla u\|_2^{2(\sigma+1)}
\!- \lambda t^{q-2^*} \|u\|_{q,a}^q
-  \|u\|_{2^*}^{2^*}\!\right] \!= -\infty.
    \end{cases}
\end{equation}
Moreover, it is also easy to see from (\ref{3hvnyr756}) that
\[ \tilde{\beta}'_0(t)
= 2\sigma \alpha_2 t^{2\sigma-1} \|\nabla u\|_2^{2(\sigma+1)}
\! - \lambda (q-2)t^{q-3} \|u\|_{q,a}^q - (2^*\! -2)t^{2^*\!-3}\|u\|_{2^*}^{2^*}, \ \forall\, t>0.
\]
As a product, we infer that
\[
\lim_{t \to 0^+} \dfrac{\tilde{\beta}'_0(t)}{t^{2\sigma-1}} = 2\sigma \alpha_2 \|\nabla u\|_2^{2(\sigma+1)} \! > 0
\,\,\,\,\,\,\, \text{and} \,\,\,\,\,\,\,   
\lim_{t \to +\infty} \dfrac{\tilde{\beta}'_0(t)}{t^{2^*\!-3}}= -(2^*\!-2) \|u\|_{2^*}^{2^*}\!< 0.
\]
Therefore, there exists $t=t_u> 0$ such that
$\tilde{\beta}_0(t)$ is increasing on $(0, t_u)$, decreasing on
$(t_u,+\infty)$ and $\tilde{\beta}'_0(t_u)=0$.\\
\textbf{(Uniqueness)} In view of equation (\ref{ahsdhshas}), we have $\Phi_u'(t)=0$ if and only if
\[
\lambda t^{q-2(\sigma+1)}\|u\|_{q,a}^{q}
+ t^{2^{*}\! -2(\sigma+1)}\|u\|_{2^*}^{2^{*}} \! =t^{-2\sigma}\|u\|^{2}
\!+ \alpha_{2}\|\nabla u\|_{2}^{2(\sigma+1)}\!.\]
Hence, we define new functions $f,g\!: (0,+\infty)\! \to \mathbb{R}$ given by
\begin{equation}\nonumber
f(t):= \lambda t^{q-2(\sigma+1)}\|u\|_{q,a}^{q}+  t^{2^{*}\! -2(\sigma+1)}\|u\|_{2^{*}}^{2^{*}} \ \ \ \ \hbox{and}  \ \ \ \ g(t)
:= t^{-2\sigma}\|u\|^{2}\!+ \alpha_{2}\|\nabla u\|_{2}^{2(\sigma+1)}\!, \ \forall\, t>0.
\end{equation}
Notice that $f, g \!\in\! C^{1}$\!. It follows from \textit{($A_0$)} that
\begin{equation}\nonumber
\lim_{t\to 0^{+}} f(t) =0;
\quad \lim_{t\to +\infty} f(t) = + \infty;
\quad \lim_{t\to 0^{+}} g(t)= +\infty \quad \hbox{and} \quad \lim_{t\to +\infty} g(t)= \alpha_{2}\|\nabla u\|_{2}^{2(\sigma+1)}>0.
\end{equation}
The latter conditions together with the fact that $f'(t)\! \geq 0$ and $-g'(t)\! \geq 0$ imply that the function $f$ is strictly increasing and the function $g$ is decreasing for all $t>0$. Now, suppose by contradiction that there exist $0 < t_{1} < t_{2} <\!+\infty$
such that $f(t_{i}) = g(t_{i})$, for all $i = 1,2$. This implies that
$$f(t_{1}) < f(t_{2}) = g(t_{2}) \leq g(t_{1}) = f(t_{1}),$$
which is a contradiction. Hence, $t_{1}\! = t_{2}$ which says that there exists a unique $t=t_{u} > 0$ such that $f(t_{u}) = g(t_{u})$.
\end{proof}

The following proposition establishes that the \textit{fibering maps} $\Phi_u$ associated with problem (\ref{edu0123}) admit exactly one critical point, which is characterized as a {\it global maximum point}. We emphasize that this maximum point will be denoted by \(t_u =t_{\lambda}^{n,-}(u)\).

\begin{proposition}\label{q76v}
Suppose that ($M_0$), ($A_0$), ($B_0$), ($V_1$), ($V_2$) and $\lambda > 0$ hold. Then, we get the following properties:
\begin{itemize}
\item[($a$)] The number \( t = t_{\lambda}^{n,-}(u)>0 \) is a global maximum point of \( \Phi_u(t) \);
\item[($b$)] It holds that
\begin{equation}\nonumber
J_{\lambda}(t_{\lambda}^{n,-}(u)u)=\displaystyle \max_{t\geq 0} J_{\lambda}(tu).
\end{equation}
\end{itemize}
\end{proposition}
\begin{proof}
The proof of item \textit{($a$)} follows exactly the same ideas discussed in Proposition \ref{sisi02}, whose details we omit. Now, we note that
\[ J_\lambda(t_{\lambda}^{n,-}(u)u)\leq \max_{t \ge 0} J_\lambda(tu). \]
On the other hand, we claim that \[ J_\lambda(t_{\lambda}^{n,-}(u)u)\geq \max_{t \ge 0} J_\lambda(tu).\]
Indeed, in view of Proposition \ref{sisi02}, we have that there exists a unique \( t = t_u > 0 \) such that
$$\frac{d}{dt} J_\lambda(tu)\Big|_{t=t_u}\!=0.$$
This implies that \( t_u \!= t_{\lambda}^{n,-}(u)>0\). Consequently, we obtain
\[\max_{t \geq 0} J_\lambda(tu)
= J_\lambda(t_u u) = J_\lambda(t_{\lambda}^{n,-}(u)u).\]
This completes the proof.
 \end{proof}

\begin{figure}[h]
\centering
\begin{minipage}[b]{0.45\linewidth}
\includegraphics[width=\linewidth]{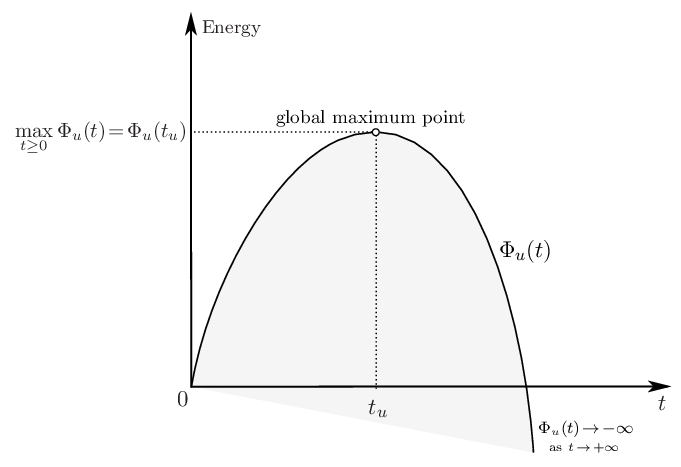}
\end{minipage}
\begin{minipage}[b]{0.44\linewidth}
\includegraphics[width=\linewidth]{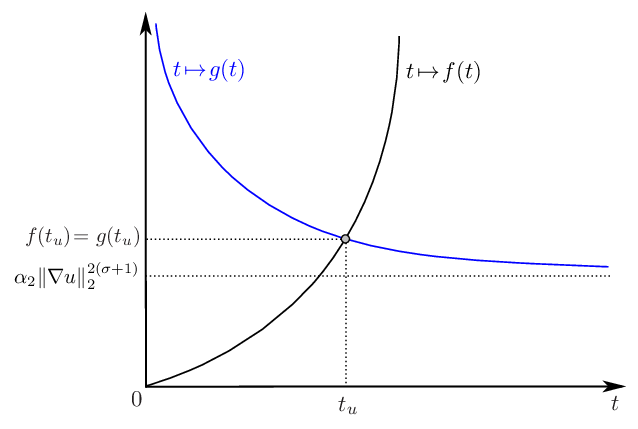}
\end{minipage}
\caption{Existence of a unique critical point $t=t_u>0$.}
\label{import6868}
\end{figure}

The next result, which assumes $\inf V(x)\! > 0$, is standard and addresses issues related to continuity.
\begin{proposition}\label{imers0123}
Suppose that ($V_1$) holds. Then, the embedding $X\! \hookrightarrow\! L^r(\mathbb{R}^N)$ is continuous for each $r\!\in\![2,2^*]$.
\end{proposition}
\begin{proof}
Assume that hypothesis \textit{($V_1$)} holds. It follows that
\begin{eqnarray}\nonumber
\|u\|_2^2 =\! \int_{\mathbb{R}^N}\! u^2 dx
\leq \frac{1}{\mathcal{V}_0}\! \int_{\mathbb{R}^N}\! V(x)u^2 dx
\leq \frac{1}{\mathcal{V}_0} \|u\|^2\!, \ \forall\, u\!\in\! X\backslash \{0\},
\end{eqnarray}
where $\alpha_1, \mathcal{V}_0 > 0$. This shows that the embedding $X\!\hookrightarrow\! L^2(\mathbb{R}^N)$ is continuous. Furthermore, the Gagliardo-Nirenberg inequality \cite[Theorem 2]{evans} together with hypothesis \textit{($V_1$)} ensures that
\begin{eqnarray}\nonumber
\|u\|_{2^*}^2\! \leq \delta\! \int_{\mathbb{R}^N}\! \left[|\nabla u|^2 + u^2\right]\! dx \!\!\!\!\! &\leq&\!\!\!\!\! \delta \max\!\left\{\!\frac{1}{\alpha_1},\frac{1}{\mathcal{V}_0}\!\right\}\!
\int_{\mathbb{R}^N}\! \left[\alpha_1 |\nabla u|^2 + V(x)u^2\right]\! dx
\\ \nonumber &=&\!\!\!\!\! \delta \max\!\left\{\!\frac{1}{\alpha_1}, \frac{1}{\mathcal{V}_0}\!\right\} \|u\|^2\!, \ \forall\, u\!\in\! X \backslash \{0\},
\end{eqnarray}
where $\delta>0$. Therefore, the embedding $X\!\hookrightarrow\! L^{2^*}\!(\mathbb{R}^N)$ is continuous. Finally, by the interpolation inequality \cite[Appendix B]{evans}, we have
$$\|u\|_r\!\leq\! \|u\|_2^{\mu} \|u\|_{2^*}^{1-\mu}\!\leq \mathcal{C} \|u\|,\ \text{where}\ \frac{1}{r} = \frac{\mu}{2} + \frac{1-\mu}{2^*},
$$
with $\mu\!\in\!(0,1)$, $\mathcal{C} > 0$ and $r\!\in\!(2, 2^*)$. We conclude that the embedding $X\!\hookrightarrow\! L^r(\mathbb{R}^N)$ is continuous for each $r\!\in\! [2, 2^*]$.
\end{proof}

\begin{proposition}\label{243545642edu}
Suppose that ($V_2$) holds. Then, the embedding $X\! \hookrightarrow\! L^r(\mathbb{R}^N)$ is compact for each $r \!\in\! [2,2^*)$.
\end{proposition}
\begin{proof}
The proof of this proposition follows the same ideas discussed in \cite[Lemma 3.3]{libra12}. We omit the details.
\end{proof}

\begin{remark}\label{shessaasss1}
Applying Hölder inequality with the conjugate exponents $\frac{2^{*}}{2^{*}\!-q}\!>\!1$ and
$\frac{2^{*}}{q}\!>\!1$, together with hypothesis \textit{($B_1$)}, we get
\begin{equation}\nonumber
\|w\|_{q,a}^{q}\leq\! \displaystyle\left(\int_{\mathbb{R}^N}\! |a(x)|^{\frac{2^{*}}{2^{*}\!-q}}dx\!\right)^{\!\!\frac{2^{*}\!-q}{2^{*}}}\!\! \displaystyle\left(\int_{\mathbb{R}^N}\! |w|^{2^*}\!dx\!\right)^{\!\!\frac{q}{2^*}}\!\!\leq \|a\|_{\frac{2^{*}}{2^{*}\!-q}} \|w\|_{2^*}^{q},\ \forall\, w\!\in\! X\backslash \{0\}.
\end{equation}
\end{remark}

\begin{proposition}\label{sjeu47338s}
Suppose that ($M_0$), ($A_0$), ($B_0$), ($B_1$), ($V_1$), ($V_2$) and $\lambda>0$ hold. Then, the energy functional $J_{\lambda}\!: X\!\to\mathbb{R}$ is well defined and belongs to $C^{2}(X,\mathbb{R})$.
\end{proposition}
\begin{proof}
By using Remark \ref{shessaasss1} and the continuous embedding
$X \!\hookrightarrow\! L^{r}(\mathbb{R}^{N})$ for each $r \!\in\! [2,2^{*}]$, we infer that
$$\|u\|_{q,a}^{q}\leq \|a\|_{\frac{2^{*}}{2^{*}\!-q}} \|u\|_{2^*}^{q}\!\leq \|a\|_{\frac{2^{*}}{2^{*}\!-q}} \mathcal{S}^{-\frac{q}{2}} \|u\|^{q}\!,\ \forall\, u \!\in\! X\backslash \{0\}.$$
Moreover, applying Hölder inequality and the continuous embedding
$X \!\hookrightarrow\! L^{r}(\mathbb{R}^{N})$ for each $r \!\in\! [2,2^{*}]$, we find $$\|u\|_{2^*}^{2^*}
\!\leq \mathcal{S}^{-\frac{2^*}{2}} \|u\|^{2^*}\!\!,\ \forall\, u \!\in\! X\backslash \{0\}.$$
We conclude that the energy functional $J_{\lambda}$ is well defined. From now on, the proof follows by standard arguments. The details are omitted.
\end{proof}

The next result guarantees that the Nehari manifold $\mathcal{N}_{\lambda}^-$ is nonempty.

\begin{lemma}\label{sjeus83822}
Suppose that ($M_0$), ($A_0$), ($B_0$), ($B_1$), ($V_1$), ($V_2$) and $\lambda > 0$ hold. Then, the Nehari set $\mathcal{N}_{\lambda}^{-}\!=\mathcal{N}_{\lambda}\neq \emptyset$. Consequently, we obtain \(\mathcal{N}_{\lambda}^{+}\!\cup \mathcal{N}_{\lambda}^{0} = \emptyset\).
\end{lemma}
\begin{proof}
Consider $u\!\in\!\mathcal{N}_{\lambda}$ a fixed function. It follows from  (\ref{fruts1}) and hypothesis \textit{($A_0$)} that
\begin{eqnarray}\nonumber
 J''_{\lambda}(u)(u,u)
\!\!\!\! &=& \!\!\!\! J''_{\lambda}(u)(u,u) - (2\sigma + 1) J'_{\lambda}(u)u \\ \nonumber
&=& \!\!\!\! -2\sigma \|u\|^{2}
\!- \lambda(q - 2(\sigma + 1))\|u\|_{q,a}^{q}
- (2^*\!-2(\sigma + 1))\|u\|_{2^*}^{2^*}\! < 0.
\end{eqnarray}
This fact implies that $u\!\in\! \mathcal{N}_{\lambda}^{-}$\!. As a result, we have that \( u \!\notin\! \mathcal{N}_{\lambda}^{+}\!\cup \mathcal{N}_{\lambda}^{0}\), that is, \(\mathcal{N}_{\lambda}^{+}\!\cup \mathcal{N}_{\lambda}^{0} = \emptyset\). This ends the proof.
\end{proof}

Given
\(\mathcal{N}_{\lambda}^{+}\!\cup \mathcal{N}_{\lambda}^{0} = \emptyset\) (see Lemma \ref{sjeus83822}), the next result shows that
$\mathcal{N}_{\lambda}$ is a $C^1$-manifold.
\begin{proposition}\label{valent561}
Suppose that ($M_0$), ($A_0$), ($B_0$), ($B_1$), ($V_1$), ($V_2$) and $\lambda > 0$ hold. Then, the Nehari set $\mathcal{N}_{\lambda}$ is a $C^1$-manifold.
\end{proposition}
\begin{proof}
We define an auxiliary function $\mathcal{H}_0\!: X\!\to \mathbb{R}$ given by
$$\mathcal{H}_0(u):=J'_{\lambda}(u)u = \|u\|^2\! + \alpha_2 \|\nabla u\|_2^{2(\sigma+1)}\!
- \lambda \|u\|_{q,a}^{q}
-  \|u\|_{2^*}^{2^*},\ \forall\, u\!\in\! X.$$
Set $
\mathcal{N}_{\lambda}\!= \mathcal{H}_0^{-1}(\{0\})
$. Hence, we deduce that $\mathcal{H}_0\!\in\! C^1(X,\mathbb{R})$ with
\begin{eqnarray}\nonumber
\mathcal{H}_0'(u)\varphi \!\!\!\!
&=& \!\!\!\!
2\langle u,\varphi \rangle
+ 2(\sigma+1)\alpha_2 \langle \nabla u,\nabla \varphi \rangle_2 \|\nabla u\|_2^{2\sigma}\!
- \lambda q\! \int_{\mathbb{R}^N}\! a(x)|u|^{q-2}u\varphi dx
- 2^*\! \int_{\mathbb{R}^N}\! |u|^{2^*\!-2}u\varphi dx \label{ou980}\\
&=& \!\!\!\!
J_{\lambda}''(u)(u,\varphi) + J_{\lambda}'(u)\varphi,\ \forall\, \varphi\!\in\! X. \nonumber
\end{eqnarray}
Our aim is to show that $\mathcal{N}_{\lambda}$ is a manifold, namely, that $\{0\}$ is a regular value of $\mathcal{H}_0$. From Lemma \ref{sjeus83822}, we get $\mathcal{N}_{\lambda}^+\! = \emptyset$ and $\mathcal{N}_{\lambda}^0 = \emptyset$. It follows from the last assertion that
$$
\mathcal{H}_0'(u)u = J_{\lambda}''(u)(u,u) = \Phi_u''(1) < 0, \ \forall\, u\! \in\! \mathcal{N}_{\lambda}.
$$
Therefore, by the Implicit Function Theorem \cite[Theorem 4.2.1]{drab}, we obtain that $\mathcal{N}_{\lambda}$ is a $C^1$-manifold. This ends the proof.
\end{proof}

\begin{proposition}\label{lipe}
Suppose that ($M_0$), ($A_0$), ($B_0$), ($B_1$), ($V_1$), ($V_2$) and $\lambda>0$ hold. Then, there exists a constant $\mathcal{C}_4>0$ such that $$\|u\|\geq \mathcal{C}_4,$$ for each $u\!\in\! \mathcal{N}_{\lambda}$. Furthermore, the Nehari set $\mathcal{N}_{\lambda}$ is closed in $X$.
\end{proposition}
\begin{proof}
We know that $\mathcal{N}_{\lambda}^{+}\! \cup \mathcal{N}_{\lambda}^{0} = \emptyset$. Thus, assume that $u\!\in\! \mathcal{N}_{\lambda}$ holds. Now, we mention that
\[
\|u\|^{2}
\!+ \alpha_{2}\|\nabla u\|_{2}^{2(\sigma+1)}
\!-\lambda \|u\|_{q,a}^{q}
- \|u\|_{2^{*}}^{2^{*}}\!
= 0.\]
The last equation together with Hölder inequality for the conjugate exponents $\frac{2^*}{q}\!>\!1$ and $\frac{2^*}{2^*\!-q}\! >\! 1$, the continuous embedding $X\!\hookrightarrow\! L^{r}(\mathbb{R}^{N})$ for each $r\!\in\![2,2^*]$, hypothesis \textit{($B_1$)} and Remark \ref{shessaasss1} ensures that
\begin{eqnarray}\nonumber
 \|u\|^{2}\!\leq\|u\|^{2}\! + \alpha_{2}\|\nabla u\|_{2}^{2(\sigma+1)}
\!\!\!\!\! &=&\!\!\!\!\! \lambda \|u\|_{q,a}^{q}
+ \|u\|_{2^{*}}^{2^{*}} \\ \nonumber
&\leq & \!\!\!\!\!  \lambda \|a\|_{\frac{2^{*}}{2^{*}\!-q}}\|u\|_{2^{*}}^{q}\!
+ \|u\|_{2^{*}}^{2^{*}} \\ \nonumber
&\leq & \!\!\!\!\!  \lambda \|a\|_{\frac{2^{*}}{2^{*}\!-q}} \mathcal{S}^{-\frac{q}{2}} \|u\|^{q}\!+ \mathcal{S}^{-\frac{2^{*}}{2}}\|u\|^{2^{*}}\!\!.
\end{eqnarray}
As a consequence, we see that
\begin{equation}\nonumber
  1\leq \lambda\|a\|_{\frac{2^{*}}{2^{*}\!-q}}\mathcal{S}^{-\frac{q}{2}}\|u\|^{q-2}\! + \mathcal{S}^{-\frac{2^{*}}{2}} \|u\|^{2^{*}\!-2}\!.
\end{equation}
Now, if $\|u\|\!\leq\! 1$, we have
$$\|u\| \geq\!
\left[\!\frac{1}{\lambda \|a\|_{\frac{2^{*}}{2^{*}\!-q}} \mathcal{S}^{-\frac{q}{2}}\!+ \mathcal{S}^{-\frac{2^{*}}{2}}}\!\right]^{\!\frac{1}{q-2}}
\!=: \mathcal{C}_{2} > 0.$$
If $\|u\|\!\geq\! 1$, we deduce that
$$\|u\| \geq\! \left[\!\frac{1}{\lambda \|a\|_{\frac{2^{*}}{2^{*}\!-q}} \mathcal{S}^{-\frac{q}{2}} \!+ \mathcal{S}^{-\frac{2^{*}}{2}}}
\!\right]^{\!\frac{1}{2^{*}\!-2}}
\!=:\mathcal{C}_{3}>0.$$
We conclude that there exists a constant $\mathcal{C}_{4} > 0$ such that
 $\|u\|\!\geq \mathcal{C}_4$, where $\mathcal{C}_{4}\!:=\!\min\{\mathcal{C}_{2},\mathcal{C}_{3}\}$. At this stage, let $(u_k)\!\subset\! \mathcal{N}_{\lambda}^-$ be such that $u_k\!\to u$ in $X$, as $k\!\to\! +\infty$. Notice also that
$$0<\mathcal{C}_4\leq\!\lim_{k \to +\infty}\!\|u_k\| = \|u\|.$$
This shows that $u \neq 0$. Since $(u_k)\!\subset\! \mathcal{N}_{\lambda}^-$ and
$J_{\lambda}\!\in\!C^{2}(X,\mathbb{R})$, we obtain
\[ \lim_{k \to +\infty} J_{\lambda}'(u_k)u_k = J_{\lambda}'(u)u = 0
\quad \text{and} \quad
\lim_{k \to +\infty} J_{\lambda}''(u_k)(u_k,u_k) = J_{\lambda}''(u)(u,u) \leq 0.\]
As a result, we have $u\!\in\! \mathcal{N}_{\lambda}^-\!\cup \mathcal{N}_{\lambda}^0$, for all $\lambda>0$. However, since the Nehari set $\mathcal{N}_{\lambda}^{0} = \emptyset$ (see Lemma \ref{sjeus83822}), we get
$u\!\in\! \mathcal{N}_{\lambda}^{-}$\!. Therefore, the Nehari set
$\mathcal{N}_{\lambda}$ is closed in $X$. This ends the proof.
\end{proof}

\begin{lemma}\label{vaca1}
Suppose that ($M_0$), ($A_0$), ($B_0$), ($B_1$), ($V_1$), ($V_2$) and $\lambda>0$ hold. Then, the energy functional $J_{\lambda}$ is coercive on $\mathcal{N}_{\lambda}$.
\end{lemma}
\begin{proof}
 Consider $u\!\in\! \mathcal{N}_{\lambda}^-$ a fixed function. Hence, by using the fact that $J_{\lambda}''(u)(u,u)<0$, it follows from  (\ref{1ajeu754}) that \begin{equation}\label{78ui}
\left(\!\dfrac{2^*\!-q}{2^*q}\!\right)\!\|u\|_{2^*}^{2^*} \!\geq\! -\!\left(\!\dfrac{q-2}{2^*q}\!\right)\!\|u\|^{2}\!- \alpha_2\! \left(\!\dfrac{q-2(\sigma+1)}{2^*q}\!\right)\! \|\nabla u\|_{2}^{2(\sigma+1)}\!.
\end{equation}
In this way, using estimate (\ref{78ui}) and hypothesis \textit{($A_0$)}, we obtain
\begin{eqnarray}\nonumber
 J_{\lambda}(u)\!\!\!\! &=& \!\!\!\! J_{\lambda}(u)-\dfrac{1}{q} J_{\lambda}'(u)u\\ \label{eudhyshw132}
&=& \!\!\!\!\! \left(\!\dfrac{q-2}{2q}\!\right)\!\|u\|^{2}\!+ \alpha_2\!\left(\!\dfrac{q-2(\sigma+1)}{2q(\sigma+1)}\!\right)\!\|\nabla u\|_{2}^{2(\sigma+1)}\!+\! \left(\!\dfrac{2^*\!-q}{2^*q}\!\right)\!\|u\|_{2^*}^{2^*} \\ \nonumber
 &>&\!\!\!\!\! \left[\!\dfrac{(q-2)(2^*\!-2)}{2^*2q}\!\right]\! \|u\|^{2}\!+ \alpha_2\!\left[\! \dfrac{(q-2(\sigma+1))(2^*\!-2(\sigma+1))}{2^*2q(\sigma+1)}\!\right]\! \|\nabla u\|_{2}^{2(\sigma+1)} \\ \label{764vide} &\geq&\!\!\!\!\! \left[\! \dfrac{(q-2)(2^*\!-2)}{2^*2q}\!\right]\!\|u\|^{2}\!.
\end{eqnarray}
Therefore, we have that $J_\lambda(u)\!\rightarrow\! +\infty$ as $\|u\|\!\rightarrow\! +\infty$. This completes the proof.
\end{proof}

In order to establish that problem (\ref{edu0123}) admits a nontrivial weak solution, we introduce the following definition.

\begin{definition}\label{jatr45}
Consider the Nehari set $\mathcal{N}_{\lambda}$. We define the following energy level:
\begin{center}
     $\displaystyle	c_{\mathcal{N}_{\lambda}^-}\!=\! \inf_{u\in \mathcal{N}_{\lambda}^-}\! J_{\lambda}(u)$.
\end{center}
\end{definition}
Based on some of the ideas developed in \cite{eduardo,libra12}, our goal is to show that $c_{\mathcal{N}_{\lambda}^-}$ is attained. This result ensures the existence of a critical point for the energy functional $J_{\lambda}$. As an immediate consequence of Definition \ref{jatr45}, we state the following proposition:

\begin{proposition}\label{quw747ywwesdd12}
Suppose that ($M_0$), ($A_0$), ($B_0$), ($B_1$), ($V_1$), ($V_2$) and $\lambda>0$ hold. Then $c_{\mathcal{N}_{\lambda}^-}\! > 0$, for all $u\!\in\! \mathcal{N}_{\lambda}^-$\!.
\end{proposition}
\begin{proof}
Consider $u\!\in\! \mathcal{N}_{\lambda}^-$ a fixed function. It is easy to see from inequality (\ref{764vide}) and Proposition \ref{lipe} that
\begin{center}
$J_\lambda(u)>\!\left[\!\dfrac{(q-2)(2^*\!-2)}{2^{*} 2q}\!\right]\! \|u\|^{2}\! \geq \!\left[\!\dfrac{(q-2)(2^*\!-2)}{2^{*} 2q}\!\right] \mathcal{C}_{4}^2>0$.
\end{center}
As a result, we conclude that $c_{\mathcal{N}_{\lambda}^-}\! > 0$. This ends the proof.
\end{proof}

The next result provides a minimax characterization of the Nehari
minimization level. More precisely, we show that the level
$c_{\mathcal N_\lambda^-}$ coincides with the mountain pass level
associated with the energy functional $J_\lambda$.

\begin{proposition}\label{prop:mountain-pass-level}
Suppose that $(M_0)$, $(A_0)$, $(B_0)$, $(B_1)$, $(V_1)$, $(V_2)$
and $\lambda>0$ hold. Define
\[
\Gamma_\lambda
:=
\left\{
\gamma\!\in\! C([0,1],X)\!:
\gamma(0)=0
\text{ and }
J_\lambda(\gamma(1))<0
\right\}
\]
and the mountain pass level
\[
c_{\mathrm{MP},\lambda}
:=\!
\inf_{\gamma\in\Gamma_\lambda}
\max_{s\in[0,1]}J_\lambda(\gamma(s)).
\]
Then,
\[
c_{\mathrm{MP},\lambda}
=
c_{\mathcal N_\lambda^-}
=\!
\inf_{u\in X\backslash\{0\}}
\max_{t\geq0}J_\lambda(tu).
\]
\end{proposition}
\begin{proof}
By Propositions \ref{sisi02} and \ref{q76v}, for each
$u\!\in\! X\backslash\{0\}$, there exists a unique $t_u>0$ such that
$t_uu\!\in\!\mathcal N_\lambda$ and
\[
J_\lambda(t_uu)
=
\max_{t\geq0}J_\lambda(tu).
\]
Moreover, by Lemma \ref{sjeus83822}, we know that $\mathcal N_\lambda\!=\mathcal N_\lambda^-$.
Thus, we have
\[ \begin{aligned}
\inf_{u\in X\backslash\{0\}}
\max_{t\geq0}J_\lambda(tu)
=\!
\inf_{u\in X\backslash\{0\}}
J_\lambda(t_uu)
=\!
\inf_{v\in\mathcal N_\lambda}
J_\lambda(v)=
c_{\mathcal N_\lambda^-}.
\end{aligned} \]
It remains to prove that
$c_{\mathrm{MP},\lambda}\!=c_{\mathcal N_\lambda^-}$.
Define
\[
H_\lambda(u)
:=
J_\lambda'(u)u
=
\|u\|^2
\!+\alpha_2\|\nabla u\|_2^{2(\sigma+1)}
-\lambda\|u\|_{q,a}^q
-\|u\|_{2^*}^{2^*}.
\]
By Remark \ref{shessaasss1} and the continuous Sobolev embedding, together with
$2<q<2^*$, there exists $\rho>0$ small enough such that $H_\lambda(u)>0$ whenever $0<\|u\|\leq\rho$. On the other hand, we deduce that
\[
\begin{aligned}
J_\lambda(u)-\frac1qH_\lambda(u)
=\!
\left(\!\frac12-\frac1q\!\right)\!\|u\|^2\! +
\alpha_2\!
\left(\!
\frac{1}{2(\sigma+1)}-\frac1q
\!\right)\!
\|\nabla u\|_2^{2(\sigma+1)} +\! \left(\!
\frac1q-\frac1{2^*}\!
\right)\!
\|u\|_{2^*}^{2^*}.
\end{aligned}
\]
Consequently, if $J_\lambda(u)<0$, then $H_\lambda(u)<0$. Now, let $\gamma\!\in\!\Gamma_\lambda$. Since $\gamma(0)=0$, by continuity
there exists $s_1>0$ small enough such that, whenever
$\gamma(s_1)\neq0$,
\[
H_\lambda(\gamma(s_1))>0.
\]
Furthermore, since $J_\lambda(\gamma(1))<0$, we obtain
\[
H_\lambda(\gamma(1))<0.
\]
By the continuity of $H_\lambda\circ\gamma$, there exists
$s_0\!\in\! (0,1)$ such that $H_\lambda(\gamma(s_0))=0$. Consequently, we find that $\gamma(s_0)\!\in\!\mathcal N_\lambda
\!=
\mathcal N_\lambda^-.
$
Therefore,
\[
\max_{s\in[0,1]}J_\lambda(\gamma(s))
\geq
J_\lambda(\gamma(s_0))
\geq
c_{\mathcal N_\lambda^-}.
\]
Taking the infimum over $\gamma\!\in\!\Gamma_\lambda$, we obtain $c_{\mathrm{MP},\lambda}
\!\geq
c_{\mathcal N_\lambda^-}.
$
Conversely, fix $u\!\in\! X\backslash\{0\}$. Since
$2^*>q>2(\sigma+1)>2$, we deduce
\[
J_\lambda(tu)\to -\infty, \ \hbox{as}\ t\!\to\!+\infty.
\]
Hence, there exists $T>t_u$ such that $J_\lambda(Tu)<0$. Define $\gamma_u(s):=sTu$, for all $s\!\in\! [0,1]
$. It follows that $\gamma_u\!\in\!\Gamma_\lambda$. Since $t_u>0$ is the
unique global maximum point of the fibering map
$t\mapsto J_\lambda(tu)$, we have
\[
\begin{aligned}
c_{\mathrm{MP},\lambda}
\leq\!
\max_{s\in[0,1]}J_\lambda(\gamma_u(s))=
\max_{0\leq t\leq T}J_\lambda(tu) =
J_\lambda(t_uu) =
\max_{t\geq0}J_\lambda(tu).
\end{aligned}
\]
Taking the infimum over $u\!\in\! X\backslash\{0\}$, we mention that
\[ c_{\mathrm{MP},\lambda}
\leq\!
\inf_{u\in X\backslash\{0\}}
\max_{t\geq0}J_\lambda(tu)
=
c_{\mathcal N_\lambda^-}.
\]
We conclude that
\[
c_{\mathrm{MP},\lambda}
=
c_{\mathcal N_\lambda^-}
=\!
\inf_{u\in X\backslash\{0\}}
\max_{t\geq0}J_\lambda(tu).
\]
This completes the proof.
\end{proof}

\section{Existence of a Palais-Smale sequence in $\mathcal{N}_{\lambda}^-$}

In this section, we establish the existence of a Palais-Smale sequence $(PS)$ at the level $c_{\mathcal{N}_{\lambda}^{-}}$. First, we note that, since the energy functional $J_\lambda$ is coercive on $\mathcal{N}_{\lambda}^{-}$, the minimizing sequence constructed earlier is bounded in $X$. We point out that part of the ideas developed in this section were inspired by \cite{edcarlos10}. Next, we present a fundamental definition.

\begin{definition}\label{duee333}
A sequence \( (u_k) \!\subset\! X \) is called a Palais-Smale sequence \((PS)_{c}\) for the functional $I_{\lambda}$ if
$$\displaystyle\lim_{k\rightarrow +\infty} I_{\lambda} (u_k) = c \quad \hbox{and} \quad \displaystyle\lim_{k\rightarrow +\infty}\! \|I_{\lambda}'(u_k)\|_{X^*}\!=0.$$
Furthermore, we say that the functional \( I_{\lambda} \) satisfies the \( (PS)_{c} \) condition if every \( (PS)_{c} \) sequence admits a convergent subsequence.
\end{definition}

The next result plays a fundamental role in obtaining a Palais-Smale sequence at level $c_{\mathcal{N}_{\lambda}^{-}}$, based on Definition \ref{duee333}.

\begin{proposition}\label{eduardo0101}
Suppose that ($M_0$), ($A_0$), ($B_0$), ($B_1$), ($V_1$), ($V_2$) and $\lambda>0$ hold. Then, we obtain the following properties:
\begin{itemize}
 \item[($a$)] Given $u\!\in\! \mathcal{N}_{\lambda}^{-}$\!, there exist $\epsilon>0$ and a differentiable function $\xi\!: B(0, \epsilon)\! \subset\! X \!\rightarrow \mathbb{R}^+$ such that $\xi(0)\!=\!1$ and $\xi(v)(u-v)\! \in\! \mathcal{N}_{\lambda}^-$\!, where $v\!\in\! B(0,\epsilon)$;
\item[($b$)] For all $u\!\in\! \mathcal{N}_{\lambda}^{-}$ and for any $v\!\in\! B(0,\epsilon)$, we get
$$\left\langle\xi'(0), v\right\rangle= \dfrac{1}{\Phi''_u(1)}\!\left[2 \langle u, v\rangle +2(\sigma+1) \alpha_2   \langle \nabla u, \nabla v\rangle_2 \|\nabla u\|_{2}^{2\sigma} \!- \lambda q\!\int_{\mathbb{R}^N}\! a(x)|u|^{q-2} u v dx - 2^{*}\! \int_{\mathbb{R}^N}\!   |u|^{2^{*}\!-2}uv dx\right]\!;$$
\item[($c$)] There exists a constant $\mathcal{C}>0$ independent of $k\!\in\! \mathbb{N}$ such that
$$\left|\left\langle J_{\lambda}'\!\left(u_k\right)\!, w \right\rangle\right| \leq \frac{\mathcal{C}}{k}\!\left[ \left\|\xi_{k}'(0)\right\|+1 \right]\!,$$
where $(u_k)\! \subset\!\mathcal{N}_{\lambda}^{-}$ is a minimizing sequence, $\xi_k\!:\! B(0, \epsilon_k) \!\to\! (0, +\infty)$ is a function, and $w\!\in\! X\backslash \{0\}$ with $\|w\|=1$.
\end{itemize}
\end{proposition}
\begin{proof}
To begin with, define $\mathcal{M}\!:X\backslash \{0\}\!\to \mathbb{R}$ by setting $\mathcal{M}(u)\!=\!\langle J_{\lambda}'(u), u\rangle$, for $u\!\in\! X\backslash \{0\}$. One readily checks that $\left\langle\mathcal{M}'(u), u\right\rangle\!=\Phi_{u}''(1)$ whenever $u\!\in\! \mathcal{N}_{\lambda}^-$. We now introduce the mapping $\mathcal{H}\!: \mathbb{R} \!\times\! X\! \to \mathbb{R}$ defined by $\mathcal{H}(\xi, w)\!=\!\left\langle J_{\lambda}'(\xi(u-w)), \xi(u-w)\right\rangle$, namely,
$$\mathcal{H}(\xi, w)= \xi^2 \|u-w\|^2 \!+ \alpha_2
 \xi^{2(\sigma+1)}  \|\nabla (u-w)\|_{2}^{2(\sigma+1)}\! - \lambda \xi^q\!\! \int_{\mathbb{R}^N}\! a(x)|u-w|^{q} dx- \xi^{2^*} \!\!\int_{\mathbb{R}^N}\!  |u-w|^{2^*}\!dx.$$
In particular, note that $\mathcal{H}(1,0)=\mathcal{M}(u)$. Next, we compute
$$
\begin{aligned}
\frac{\partial}{\partial \xi}  \mathcal{H}(\xi,w)\! = 2\xi \|u-w\|^2\! + 2(\sigma+1) \alpha_2
 \xi^{2\sigma+1}  \|\nabla (u-w)\|_{2}^{2(\sigma+1)} \!- q\lambda \xi^{q-1}\!\! \int_{\mathbb{R}^N} \!a(x)|u-w|^{q} dx- 2^*\xi^{2^*\!-1} \!\!\int_{\mathbb{R}^N}\! |u-w|^{2^*}\!dx.
\end{aligned}$$
It follows that
$\frac{\partial}{\partial \xi} \mathcal{H}(1,0)=\Phi_{u}''(1)<0$, for each $u\!\in\! \mathcal{N}_{\lambda}^{-}$. As a consequence, by applying the Implicit Function Theorem \cite[Theorem 4.2.1]{drab} to $\mathcal{H}$, we obtain the existence of $\epsilon>0$ and a differentiable function $\xi\!: \!B(0,\epsilon)\!\subset\! X \!\to\mathbb{R}^+$ such that $\xi(0)=1$ and $\mathcal{H}(\xi(w),w)=0$, for all $w\!\in\! B(0, \epsilon)$. These conditions ensure that $\xi(w)(u-w)\! \in\! \mathcal{N}_{\lambda}^-$, for all $w\!\in\! B(0,\epsilon)$. This completes the proof of item \textit{($a$)}. At this stage, we proceed to prove item \textit{($b$)}. To this end, we observe that
\begin{equation*}
\left\langle\xi'(w), v\right\rangle=-\frac{\left\langle\partial_{2} \mathcal{H}(\xi(w), w), v\right\rangle}{\partial_{1} \mathcal{H}(\xi(w), w)}  \quad \hbox{and}  \quad \left\langle\xi'(0), v\right\rangle = -\frac{\left\langle\partial_{2} \mathcal{H}(\xi(0), 0) ,v\right\rangle}{\partial_{1} \mathcal{H}(\xi(0), 0)}.
\end{equation*}
Here, $\partial_{1} \mathcal{H}$ and $\partial_{2} \mathcal{H}$ stand for the partial derivatives with respect to the first and second variables, respectively. As a product, we mention that \begin{eqnarray}\nonumber
 \left\langle\partial_{2} \mathcal{H}(\xi(w), w), v\right\rangle \!\!\!\!\!&=&\!\!\!\!\! \displaystyle -2\xi^2\! \left(\int_{\mathbb{R}^N} \!\alpha_1 |\nabla(u-w)| \nabla v dx+\! \int_{\mathbb{R}^N}\! V(x) (u-w) v dx \!\right) \\ \nonumber
& &\!\!\!\!\! \displaystyle - 2(\sigma+1) \alpha_2
 \xi^{2(\sigma+1)}\! \!\left(\int_{\mathbb{R}^N}  \!\nabla(u-w) \nabla v  dx\!\right) \!\!\left(\int_{\mathbb{R}^N}\!  |\nabla(u-w)|^2  dx\!\right)^{\!\!\sigma} \\ \nonumber
& &\!\!\!\!\! + q\lambda \xi^q\! \!\int_{\mathbb{R}^N}\! a(x)|u-w|^{q-2}(u-w)v dx + 2^* \xi^{2^*}\!\! \int_{\mathbb{R}^N}\! |u-w|^{2^*\!-2}(u-w)v dx.
\end{eqnarray}
In particular, by taking $w=0$ and $\xi=\xi(0)=1$, we arrive at
$$\left\langle\xi'(0), v\right\rangle= \dfrac{1}{\Phi''_u(1)}\!\left[2 \langle u, v\rangle +2(\sigma+1) \alpha_2   \langle \nabla u, \nabla v\rangle_2 \|\nabla u\|_{2}^{2\sigma} \!- \lambda q\!\int_{\mathbb{R}^N}\! a(x)|u|^{q-2} u v dx - 2^{*}\! \int_{\mathbb{R}^N}\!   |u|^{2^{*}\!-2}uv dx\right]\!,$$
for all $u\!\in\! \mathcal{N}_{\lambda}^-$. This completes the proof of item \textit{($b$)}.

Now, let $(u_k)\! \subset\! \mathcal{N}_{\lambda}^{-}$ be a minimizing sequence. As previously established, there exists a function $\xi_k\!:\! B(0, \epsilon_k) \!\to\! (0, +\infty)$, for some $\epsilon_k > 0$, such that $\xi_k(0) \!=\! 1$ and $\xi_k(w)(u_k - w)\!\in\! \mathcal{N}_{\lambda}^{-}$\!, for all $w \!\in\! B(0, \epsilon_k)$. Fix $k$ and take $\rho\!\in\! (0, \epsilon_k)$. For each $u \!\in\! X \backslash \{0\}$, define the auxiliary function $w_{\rho} =\rho w \!\in\! B(0, \epsilon_k)$. Setting $\eta_{\rho} \!= \xi_k(w_{\rho})(u_k - w_{\rho})\! \in\! \mathcal{N}_{\lambda}^{-}$\!, we can apply Ekeland Variational Principle \cite[Theorem 7.4.19]{drab} to obtain
\begin{equation}\label{fieruere}
J_{\lambda}\!\left(u_k\right) \leq c_{\mathcal{N}_{\lambda}^-}\! +\dfrac{1}{k}  \quad \hbox{and}\quad J_{\lambda}\!\left(\eta_{\rho}\right)-J_{\lambda}\!\left(u_k\right) \geq -\frac{1}{k} \left\|\eta_{\rho}-u_k\right\|.
\end{equation}
One can verify also that $\sup_k \|u_k\|\! \!<\! +\infty$. Notice that
$$\lim _{\rho \rightarrow 0} w_{\rho}=0 \quad \hbox{and} \quad \lim _{\rho \rightarrow 0} \xi_k( w_{\rho})=\xi_k(0)=  1.$$
By continuity of $J_{\lambda}'$, it follows that $J_{\lambda}'\!\left(\eta_{\rho}\right)\! \to\! J_{\lambda}'\!\left(u_k\right)$, as $\rho \!\rightarrow\! 0$. Hence, invoking the Mean Value Theorem, there exists $d \!\in\! (0,1)$ such that
\begin{eqnarray*}
J_{\lambda}\!\left(\eta_{\rho}\right)-J_{\lambda}\!\left(u_k\right) \!\!\!\!\!& =&\!\!\!\!\!\left\langle J_{\lambda}'\!\left((1-d) \eta_{\rho}+d u_k\right)\!,\, \eta_{\rho}-u_k\right\rangle \\
& =&\!\!\!\!\!\left\langle J_{\lambda}'\!\left(\eta_{\rho}+d\!\left(u_k-\eta_{\rho}\right)\right)-J_{\lambda}'\!\left(u_k\right)\!,\, \eta_{\rho}-u_k\right\rangle + \left\langle J_{\lambda}'\! \left(u_k\right)\!,\, \eta_{\rho}-u_k\right\rangle.
\end{eqnarray*}
Combining this identity with (\ref{fieruere}), we have
\begin{equation*}
-\dfrac{1}{k}\!\left\|\eta_{\rho}-u_k\right\| \leq\! \left\langle J_{\lambda}'\!\left(u_k\right)\!, \eta_{\rho}-u_k\right\rangle +o_{\rho}(1)\!\left\|\eta_{\rho}-u_k\right\|,
\end{equation*}
where we used that $\eta_{\rho} \! \to u_k$, as $\rho \!\to \!0$. Using the fact that  $\eta_{\rho}\! = \xi_k(w_{\rho})(u_k - w_{\rho})\! \in \!\mathcal{N}_{\lambda}^{-}$\!, we infer that
$$-\dfrac{1}{k}\!\left\|\eta_{\rho}-u_k\right\| \!+o_{\rho}(1)\!\left\|\eta_{\rho}-u_k\right\| \leq\! \left\langle J_{\lambda}'\!\left(u_k\right)\!,\, \xi_{k}\!\left(w_{\rho}\right)\!\left(u_k-w_{\rho}\right)-u_k\right\rangle = \left\langle J_{\lambda}'\!\left(u_k\right)\!, -w_{\rho}\right\rangle+ \left(\xi_{k}\!\left(w_{\rho}\right)-1\right)\!\left\langle J_{\lambda}'\!\left(u_k\right)\!,\, u_k-w_{\rho}\right\rangle\!.$$
Observe that $\left\langle J_{\lambda}'\!\left(\eta_{\rho}\right)\!, \eta_{\rho} \right\rangle \!=\! 0$. Therefore,
\begin{equation}\label{djeushsge}
\left\langle J_{\lambda}'(u_k), w \right\rangle \leq \frac{\left\|\eta_{\rho}-u_k\right\|}{k \rho}\!+o_{\rho}(1) \frac{\left\|\eta_{\rho}-u_k\right\|}{\rho}  +\frac{\left(\xi_{k}\!\left(w_{\rho}\right)-1\right)}{\rho}\!\left\langle J_{\lambda}'\!\left(u_k\right)-J_{\lambda}'\! \left(\eta_{\rho}\right)\!,\, u_k-w_{\rho}\right\rangle.
\end{equation}
Moreover, we observe that
$$
\lim _{\rho \rightarrow 0} \frac{\left|\xi_{k} \left(w_{\rho}\right)-1\right|}{\rho}= \left|\left\langle \xi_{k}'(0), \|w\| \right\rangle\right| \leq \left\|\xi_{k}'(0)\right\|.
$$
By the triangle inequality, we obtain
$$\left\|\eta_{\rho}-u_k\right\| \!\leq\! \left|\xi_k\! \left(w_{\rho}\right)-1\right|\!\left\|u_k\right\|+ \rho\!\left|\xi_k\!\left(w_{\rho}\right)\right|\!,$$
which yields
\begin{equation}\label{eu57574}
 \lim _{\rho \rightarrow 0} \frac{\left\|\eta_{\rho}-u_k\right\|}{\rho}
 \!\leq \!\left\|\xi_{k}'(0)\right\|\!\left\|u_k\right\|\! + \mathcal{C}  \leq \mathcal{C}_0\!\left[\left\|\xi_{k}'(0)\right\|\!+1 \right]\!.
\end{equation}
Combining (\ref{djeushsge}) and (\ref{eu57574}), we deduce that
$$\lim _{\rho \rightarrow 0}\!\left[\frac{\left\|\eta_{\rho}-u_k\right\|}{k \rho}\!+o_{\rho}(1) \frac{\left\|\eta_{\rho}-u_k\right\|}{\rho} +\frac{\left(\xi_{k}\!\left(w_{\rho}\right)-1\right)}{\rho}\!\left\langle J_{\lambda}'\!\left(u_k\right)-J_{\lambda}'\!\left(\eta_{\rho}\right)\!,\, u_k-w_{\rho}\right\rangle \right]\!\leq \frac{\mathcal{C}_0}{k}\!\left[\left\|\xi_{k}'(0)\right\| \!+1 \right]\!.$$
We conclude that
$$\left|\left\langle J_{\lambda}'(u_k), w \right\rangle\right|\leq \frac{\mathcal{C}_0}{k}\!\left[\left\|\xi_{k}'(0)\right\|\!+1\right]\!.$$
This ends the proof of item \textit{($c$)}.
\end{proof}

\begin{proposition}\label{27wywywywa}
Suppose that ($M_0$), ($A_0$), ($B_0$), ($B_1$), ($V_1$), ($V_2$) and $\lambda>0$ hold. Then, there exists a constant $\tilde{\mathcal{C}}>0$ that does not depend on $k\!\in\! \mathbb{N}$ such that
$\left\|\xi_{k}'(0)\right\|\! \leq \tilde{\mathcal{C}}$.
\end{proposition}
\begin{proof}
Let $(u_k)$ be a minimizing sequence in $\mathcal{N}_{\lambda}^-$\!. In view of item \textit{($b$)} of Proposition \ref{eduardo0101}, we define an auxiliary function $\mathcal{T}\!: X\backslash\{0\} \!\to \mathbb{R}$ given by \begin{equation}\nonumber
\mathcal{T}(v)= 2 \langle u_k,v\rangle +2(\sigma+1) \alpha_2 \langle \nabla u_k, \nabla v\rangle_2 \|\nabla u_k\|_{2}^{2\sigma} \!- \lambda q\! \int_{\mathbb{R}^N}\! a(x)|u_k|^{q-2} u_k v dx - 2^{*} \! \int_{\mathbb{R}^N}\!   |u_k|^{2^{*}\!-2} u_k v dx,
\end{equation}
for all $v\!\in\! X\backslash\{0\}$. A simple calculation shows that
\begin{eqnarray}\nonumber
\left|\mathcal{T}(v)\right|\!\!\!\!\! &\leq& \!\!\!\!\! 2\! \displaystyle\int_{\mathbb{R}^N} \! \left(\alpha_1 |\nabla u_k| |\nabla v| +V(x) |u_k| |v|\right)\!dx +2(\sigma+1) \alpha_2\! \left(  \displaystyle\int_{\mathbb{R}^N} \! |\nabla u_k| |\nabla v| dx\! \right)\! \|\nabla u_k\|_{2}^{2\sigma}\\ \nonumber & &\!\!\!\!\!\!\! + \lambda q\! \int_{\mathbb{R}^N}\! |a(x)| |u_k|^{q-1} |v| dx + 2^{*}\! \int_{\mathbb{R}^N}\! |u_k|^{2^{*}\!-1} |v|dx.
\end{eqnarray}
Applying Hölder inequality and the fact that $(u_k)$ is a bounded sequence in $X$, we find that
\begin{equation}\label{9588euusja}
\displaystyle\int_{\mathbb{R}^N} \! \left(\alpha_1 |\nabla u_k| |\nabla v| +V(x) |u_k| |v| \right)\!dx \leq \tilde{\mathcal{C}}_0 \|v\|,
\end{equation}
and
\begin{eqnarray}\nonumber
\left(\displaystyle\int_{\mathbb{R}^N}\! |\nabla u_k| |\nabla v| dx\!\right)\!\|\nabla u_k\|_{2}^{2\sigma}\!\!\!\!\!\! &\leq&\!\!\!\!\! \dfrac{\tilde{\mathcal{C}}_1}{\alpha_1}\! \left(  \displaystyle\int_{\mathbb{R}^N} \! \alpha_1 |\nabla u_k|^2 dx\! \right)^{\!\!\frac{1}{2}}\! \left(  \displaystyle\int_{\mathbb{R}^N} \! \alpha_1 |\nabla v|^2 dx\! \right)^{\!\!\frac{1}{2}}\\ \label{fruttas12121} &\leq&\!\!\!\!\! \tilde{\mathcal{C}}_2 \|u_k\| \|v\|\! \leq \tilde{\mathcal{C}}_3 \|v\|.
\end{eqnarray}
Now, by using Hölder inequality with the conjugate exponents $\frac{2^{*}}{2^{*}\!-q}\!>\!1$, $\frac{2^{*}}{q-1}\!>\!1$ and $2^{*}$, together with hypothesis \textit{($B_1$)}, continuous embedding $X\! \hookrightarrow\!L^{r}(\mathbb{R}^N)$ for each $r\!\in\! [2,2^{*}]$, and the fact that $(u_k)$ is a bounded sequence in $X$, we obtain
\begin{eqnarray}\nonumber
\int_{\mathbb{R}^N}\! |a(x)| |u_k|^{q-1}|v|dx\!\!\!\!\! &\leq&\!\!\!\!\!\!
\left(\int_{\mathbb{R}^N}\! |a(x)|^{\frac{2^{*}}{2^{*}\!-q}} dx\! \right)^{\!\!\frac{2^{*}\!-q}{2^{*}}}\!\! \left( \int_{\mathbb{R}^N} \!|u_k|^{2^*}\!dx\!\right)^{\!\!\!\frac{q-1}{2^*}}
\!\!\left( \int_{\mathbb{R}^N}\! |v|^{2^*}\!dx \!\right)^{\!\!\frac{1}{2^*}} \\ \nonumber &=& \!\!\!\!\!
\|a\|_{\frac{2^{*}}{2^{*}\!-q}}  \|u_k\|_{2^*}^{q-1} \|v\|_{2^*} \\ \label{fdkeus26} &\leq & \!\!\!\!\!
\|a\|_{\frac{2^{*}}{2^{*}\!-q}} \mathcal{S}^{-\frac{q-1}{2}} \|u_k\|^{q-1} \mathcal{S}^{-\frac{1}{2}} \|v\|\\ &\leq&\!\!\!\!\! \tilde{\mathcal{C}}_4 \|v\|,
\end{eqnarray}
and
\begin{eqnarray}\label{t7y37}
\int_{\mathbb{R}^N}\! |u_k|^{2^{*}\!-1} |v| dx
\leq\!
\left(\int_{\mathbb{R}^N} \!|u_k|^{2^*}\!dx \!\right)^{\!\!\!\frac{2^*\!-1}{2^*}}\!\!\left(\int_{\mathbb{R}^N} \! |v|^{2^*}\! dx \!\right)^{\!\!\frac{1}{2^*}}\! = \|u_k\|_{2^*}^{2^*\!-1}  \|v\|_{2^*}\! \leq \mathcal{S}^{-\frac{2^*\!-1}{2}} \|u_k\|^{2^*\! -1} \mathcal{S}^{-\frac{1}{2}}  \|v\| \!\leq \tilde{\mathcal{C}}_5 \|v\|.
\end{eqnarray}
Hence, by combining estimates (\ref{9588euusja}), (\ref{fruttas12121}), (\ref{fdkeus26}) and (\ref{t7y37}), we have that there exists a constant $\tilde{\mathcal{C}}_6 > 0$ that does not depend on $k\!\in\!\mathbb{N}$ such that $|\mathcal{T}(v)|\! \leq \tilde{\mathcal{C}}_6 \|v\|$. We now claim that $\Phi''_{u_k}(1)= J''_{\lambda}(u_k)(u_k, u_k)\leq \!-\tilde{\mathcal{C}}_7$, for some constant $\tilde{\mathcal{C}}_7>0$ and for each $(u_k)\!\subset\! \mathcal{N}_{\lambda}^{-}$\!. Indeed, we observe from  (\ref{rufyr5765}) that
\begin{equation*}
J''_{\lambda}(u_k)(u_k, u_k) =
-2\sigma \|u_k\|^2\! -\lambda(q-2(\sigma+1))\|u_k\|_{q,a}^{q} - (2^*\!-2(\sigma+1))\|u_k\|_{2^*}^{2^*}\!\leq\! -2\sigma \|u_k\|^2.
\end{equation*}
According to Proposition \ref{lipe}, we observe that $\|u_k\|\geq \mathcal{C}_4>0$, for all $(u_k)\!\subset\! \mathcal{N}_{\lambda}^{-}$\!. As a consequence, we infer that
$$\Phi''_{u_k}(1)= J''_{\lambda}(u_k)(u_k, u_k) \leq \! -2\sigma \mathcal{C}_4^2.$$
Therefore, there exists a constant $\tilde{\mathcal{C}}_7>0$ such that $\Phi''_{u_k}(1)= J''_{\lambda}(u_k)(u_k, u_k)\leq \!-\tilde{\mathcal{C}}_7$.  We conclude that there exists a constant $\tilde{\mathcal{C}}>0$ that does not depend on $k\!\in\! \mathbb{N}$ such that
$\left\|\xi_{k}'(0)\right\|\! \leq \tilde{\mathcal{C}}$. The proof is complete.
\end{proof}

\section{Existence of a weak solution in $\mathcal{N}_{\lambda}^-$}

In this section, we establish the existence of a nontrivial weak solution to the main problem, even in the presence of a critical term. The adopted strategy consists in proving the existence of a critical point for the energy functional associated with the main problem. To this end, we state the following result.

\begin{proposition}\label{6443ew}
Suppose that ($M_0$), ($A_0$), ($B_0$), ($B_1$), ($V_1$), ($V_2$) and $\lambda>0$ hold. Let $(u_k)\!\subset\!\mathcal{N}_{\lambda}^{-}$ be a sequence $(PS)_{c_{\mathcal{N}_{\lambda}^{-}}}$ for the energy functional \( J_{\lambda}\). Then, \( (u_k)\) is a bounded sequence in \( X \).
\end{proposition}
\begin{proof}
Let $(u_k)\!\subset\!\mathcal{N}_{\lambda}^{-}$ be a sequence $(PS)_{c_{\mathcal{N}_{\lambda}^{-}}}$ for the energy functional $J_{\lambda}$. This fact, together with Definition \ref{duee333}, equation (\ref{eudhyshw132}) and hypothesis\! \textit{($A_0$)}, implies that
$$c_{\mathcal{N}_{\lambda}^{-}}\! + o_k(\|u_k\|) = J_{\lambda}(u_k) - \frac{1}{q} J'_{\lambda}(u_k)u_k \geq\! \left(\! \frac{q-2}{2q}\! \right)\! \|u_k\|^2\!,$$
as $k\!\to\! +\infty$. Consequently, we get
$$\|u_k\| \leq\!
\left[\frac{2q c_{\mathcal{N}_{\lambda}^{-}}\! + 2q o_k(\|u_k\|)}{q-2}\right]^{\!\frac{1}{2}}\!,$$
which completes the proof of the proposition.
\end{proof}

Our goal here is to establish that every Palais-Smale sequence in $\mathcal{N}_{\lambda}^{-}$ admits a subsequence that converges strongly in $X$. The proof strategy relies on the Lions Concentration Compactness Principle \cite{lions1985}, combined with the ideas developed in Proposition 2 of \cite{chabrowski1995} and Lemma 4.4 of \cite{silva20243}. Based on these arguments, we state the following result.

\begin{lemma}\label{critico1}
Suppose that ($M_0$), ($A_0$), ($B_0$), ($B_1$), ($V_1$), ($V_2$) and $\lambda>0$ hold. Let $(u_k)\!\subset\! \mathcal{N}_{\lambda}^{-}$ be a sequence $(PS)_{c_{\mathcal{N}_{\lambda}^{-}}}$ for the energy functional $J_{\lambda}$, where $c_{\mathcal{N}_{\lambda}^{-}}\!<c_*$ with
\begin{equation*}
c_*\! := \dfrac{1}{N} (\alpha_1 \mathcal{S}_2)^{\!\frac{N}{2}}   \!+\!   \left(\!\dfrac{2^*\!-2(\sigma+1)}{2^*2(\sigma+1)}\!\right) \alpha_2^{\frac{2^*}{2^*\! -2(\sigma+1)}} \mathcal{S}_2^{\frac{2^*\!(\sigma+1)}{2^*\!-2(\sigma+1)}} \!>0.
\end{equation*}
Then $u_k \!\to u$ in $X$, as $k\!\to\!+\infty$.
\end{lemma}
\begin{proof}
Let $(u_k)\!\subset\! \mathcal{N}_{\lambda}^{-}$ be a sequence $(PS)_{c_{\mathcal{N}_{\lambda}^{-}}}$ for the energy functional $J_{\lambda}$. It is easy to see that
\begin{equation}\nonumber
\int_{\mathbb{R}^N}\! |u_k|^{2^*}\!dx =\!
\int_{B_R}\!|u_k|^{2^*}\!dx +\!
\int_{\mathbb{R}^N\backslash B_R}\!|u_k|^{2^*}\!dx,
\end{equation}
where $B_R\!:=\!\{x\!\in\!\mathbb{R}^N\!\!:|x|\!<\! R\}$ is an open ball of radius $R>0$ centered at the origin. Initially, we claim that
\begin{equation}\label{283ury3w1}
\lim_{k\to+\infty}\! \int_{B_R}\! |u_k|^{2^*}\! dx=\! \int_{B_R}\! |u|^{2^*}\! dx.
\end{equation}
Indeed, by using the fact that $(u_k)$ is bounded in $X$ (see Proposition \ref{6443ew}), there exists a subsequence, still denoted by $(u_k)$ and $u\!\in\! X$ such that
\begin{equation}
\begin{cases}
u_k \rightharpoonup u \text{ in } X;\\
u_k\! \to u \text{ in } L^r(B_R),\! \text{ with } r\!\in\! [1,2^*);\\
u_k(x)\! \to u(x)\ a.e. \text{ in } B_R;\\
|u_k(x)|\leq h_r(x),\! \text{ with } h_r\!\in\! L^r(B_R) \text{ and } r\!\in\! [1,2^*).
\end{cases}
\end{equation}
By Lions Concentration Compactness Principle \cite{lions1985}, up to a subsequence, there exists at most a countable set $\tilde{J}$, points $\{x_j\}_{j\in \tilde{J}}\subset \overline{B_R}$, and values $\{\mu_j\}_{j\in \tilde{J}}\subset \mathbb{R}^+$ and $\{\nu_j\}_{j\in \tilde{J}}\subset\mathbb{R}^+$ such that
\begin{equation}\label{akska89912}
|\nabla u_k|^2\!\rightharpoonup d\mu \ge |\nabla u|^2 \! + \sum_{j\in \tilde{J}}\mu_j\delta_{x_j} \quad \hbox{and} \quad |u_k|^{2^*}\!\! \rightharpoonup d\nu
= |u|^{2^*}\!\! + \sum_{j\in \tilde{J}}\nu_j\delta_{x_j},
\end{equation}
(weak-$^\ast$ convergence in the sense of measures), where $\delta_{x_j}$ is the Dirac measure concentrated at $x_j$. Moreover, we also get
\begin{equation}\nonumber
\mu_j\!\geq \mathcal{S}_2 \nu_j^{\frac{2}{2^*}}\!, \ \hbox{for all}\ j\!\in\! \tilde{J}.
\end{equation}
Note that $\mathcal{S}_2>0$ is the best constant for the continuous Sobolev embedding $\mathcal{D}^{1,2}(\mathbb{R}^N)\!\hookrightarrow\! L^{2^*}\!(\mathbb{R}^N)$. We now claim that the set $\tilde{J}$ is empty. Indeed, arguing by contradiction, suppose that there exists an index $j_0\!\in\!\tilde{J}$. In this way, fix $j\!\in\!\tilde{J}$ and define a cutoff function $\phi_\varepsilon\!\in\! C_0^\infty(\mathbb{R}^N)$ given by
\[
\phi_{\varepsilon}(x)=\!
\begin{cases}
1, & \hbox{if}\ x\!\in\! B(x_j,\varepsilon),\\
0, & \hbox{if}\ x\!\in\! \mathbb{R}^N\backslash B(x_j,2\varepsilon),
\end{cases}
\]
with $|\nabla \phi_{\varepsilon}(x)|\!\leq\! \frac{2}{\varepsilon}$ in $B(x_j,2\varepsilon)\backslash B(x_j,\varepsilon)$ and $0\!\leq\! \phi_{\varepsilon}(x) \!\leq\! 1$, for all $\varepsilon>0$. It is important to emphasize that
\begin{align}\nonumber
\|u_k\phi_{\varepsilon}\|^2
&=
\int_{\mathbb{R}^N}\!
\left[\alpha_1
|\nabla (u_k\phi_{\varepsilon})|^2
\!+
V(x)|u_k\phi_{\varepsilon}|^2
\right]\!dx\\ \nonumber &\leq
2\alpha_1\!\int_{\mathbb{R}^N}\! |\phi_{\varepsilon}|^2|\nabla u_k|^2 dx
+ 2\alpha_1\! \int_{\mathbb{R}^N}\! |u_k|^2|\nabla \phi_{\varepsilon}|^2 dx
+\!\int_{\mathbb{R}^N}\! V(x)|u_k|^2|\phi_{\varepsilon}|^2 dx.
\end{align}
Thus, using the definition of the function $\phi_{\varepsilon}$ and the fact that $(u_k)$ is a bounded sequence in $X$, we have that each of the above integrals is finite, and we conclude that $(u_k \phi_{\varepsilon})$ is a bounded sequence in $H^1(\mathbb{R}^N)$. Now, by using the fact that $(u_k)\!\subset\! \mathcal{N}_{\lambda}^{-}$ is a Palais-Smale sequence, we mention that $J_{\lambda}(u_k)\!\to c_{\mathcal{N}_{\lambda}^{-}}$ and $J'_{\lambda}(u_k)\!\to 0$, as $k\!\to\! +\infty$. This means that
\begin{align}\nonumber
0 &= \lim_{\varepsilon\to 0}\lim_{k\to+\infty}\!
\langle J'_{\lambda}(u_k),u_k\phi_{\varepsilon}\rangle\\ \nonumber & =\lim_{\varepsilon\to 0}\lim_{k\to+\infty}\!
\left[\!\left(\alpha_1\!+\alpha_2\|\nabla u_k\|_2^{2\sigma}\right)\!
\int_{\mathbb{R}^N}\!\nabla u_k \nabla (u_k\phi_{\varepsilon})dx +\! \int_{\mathbb{R}^N}\! V(x)u_k^2\phi_{\varepsilon}dx
-\lambda\!\int_{\mathbb{R}^N}\! a(x)|u_k|^{q}\phi_{\varepsilon}dx
-\!\int_{\mathbb{R}^N}\! |u_k|^{2^*}\!\phi_{\varepsilon}dx
\right] \\ \nonumber &=\lim_{\varepsilon\to 0}\lim_{k\to+\infty}\!
\left[\!\left(\alpha_1\!+\alpha_2\|\nabla u_k\|_2^{2\sigma}\right)\! \int_{\mathbb{R}^N}\!|\nabla u_k|^2\phi_{\varepsilon}dx
+\!\left(\alpha_1\!+\alpha_2\|\nabla u_k\|_2^{2\sigma}\right)\!
\int_{\mathbb{R}^N}\!u_k \nabla u_k \nabla\phi_{\varepsilon}dx \right. \\ \label{ajdu7wyah} & \left. \quad\quad\quad\quad\quad \ \, +\! \int_{\mathbb{R}^N}\! V(x)|u_k|^2\phi_{\varepsilon}dx
-\lambda\!\int_{\mathbb{R}^N}\! a(x)|u_k|^{q}\phi_{\varepsilon}dx
-\!\int_{\mathbb{R}^N}\! |u_k|^{2^*}\!\phi_{\varepsilon}dx
\right]\!.
\end{align}
In view of hypothesis \textit{($V_1$)} and Proposition \ref{6443ew}, we obtain $\|\nabla u_k\|_2^{2\sigma}\!\!\leq\! \alpha_1^{-\sigma}\|u_k\|^{2\sigma}\!\!\leq\! \mathcal{C}_2$, with $\mathcal{C}_2\!>0$. This fact, together with the Cauchy-Schwarz inequality and Hölder inequality, ensures that
\begin{align}\nonumber
\left(\alpha_1\!+\alpha_2\|\nabla u_k\|_2^{2\sigma}\right)\! \left|
\int_{B_R}\! u_k\nabla u_k \nabla\phi_{\varepsilon} dx
\right| &\leq
\left(\alpha_1\!+\alpha_2\|\nabla u_k\|_2^{2\sigma}\right)\!
\int_{B_R}\! |u_k| |\nabla u_k||\nabla\phi_\varepsilon|dx \\ \nonumber
&\leq\mathcal{C}_1 \!
\left(\int_{B_R} \! |\nabla u_k|^2 dx\!\right)^{\!\!\frac{1}{2}}\!
\left(\int_{B_R}\! |\nabla\phi_\varepsilon|^2 |u_k|^2dx\!\right)^{\!\!\frac{1}{2}} \\ \nonumber
&\leq \mathcal{C}_1\!
\left(\int_{\mathbb{R}^N}\! |\nabla u_k|^2 dx\!\right)^{\!\!\frac{1}{2}}\!
\left(\int_{B(x_j,2\varepsilon)}\!|\nabla\phi_\varepsilon|^2 |u_k|^2dx\!\right)^{\!\!\frac{1}{2}} \\ \nonumber
&\leq \mathcal{C}_3\! \left(\int_{B(x_j,2\varepsilon)}\!|\nabla\phi_\varepsilon|^2 |u_k|^2dx\!\right)^{\!\!\frac{1}{2}}\!.
\end{align}
Hence, by using that $u_k\!\to u$ in $L^2(B_R)$, Hölder inequality with conjugate exponents $\frac{2^*}{2}\!>\!1$ and $\frac{2^*}{2^*\!-2}\!>\!1$, Dominated Convergence Theorem and the fact that $|\nabla \phi_{\varepsilon}(x)|\!\le\! \frac{2}{\varepsilon}$ in $B(x_j,2\varepsilon)\backslash B(x_j,\varepsilon)$, we find that \begin{align}\nonumber
\lim_{\varepsilon\to 0}\lim_{k\to +\infty}\! \left(\alpha_1\!+\alpha_2\|\nabla u_k\|_2^{2\sigma}\right)\! \left|
\int_{B_R}\! u_k\nabla u_k \nabla\phi_{\varepsilon}dx
\right| &\leq \mathcal{C}_3
\lim_{\varepsilon\to 0}\lim_{k\to +\infty}\! \left(\int_{B(x_j,2\varepsilon)}\! |\nabla\phi_\varepsilon|^2 |u_k|^2dx\!\right)^{\!\!\frac{1}{2}} \\ \nonumber
&\leq \mathcal{C}_3
\lim_{\varepsilon\to 0}\!
\left(\int_{B(x_j,2\varepsilon)}\! |\nabla\phi_\varepsilon|^N dx \!\right)^{\!\!\frac{1}{N}}\!\!
\left(\int_{B(x_j,2\varepsilon)}\!|u|^{2^*}\!dx\!\right)^{\!\!\frac{1}{2^*}} \\\nonumber
&\leq \mathcal{C}_3
\lim_{\varepsilon\to 0}\!
\left(\int_{B(x_j,2\varepsilon)}\! \left(\frac{2}{\varepsilon}\right)^{\!\! N}\! dx\!\right)^{\!\!\frac{1}{N}}\!\!
\left(\int_{B(x_j,2\varepsilon)}\!|u|^{2^*}\!dx\!\right)^{\!\!\frac{1}{2^*}} \\ \label{e848uei2213}
&\leq \mathcal{C}_4
\lim_{\varepsilon\to 0}\!
\left(\int_{B(x_j,2\varepsilon)}\! |u|^{2^*}\! dx\!\right)^{\!\!\frac{1}{2^*}}\!=0,
\end{align}
where $\mathcal{C}_3$ and $\mathcal{C}_4$ denote positive constants independent of $k\!\in\!\mathbb{N}$ and $\varepsilon>0$. Furthermore, by using the fact that $a\!\in\! L^\infty(\mathbb{R}^N)$, Hölder inequality with conjugate exponents $\frac{2^*}{q}\!>\!1$ and $\frac{2^*}{2^*\!-q}\!>\!1$, the continuous embedding $X\!\hookrightarrow\! L^r(\mathbb{R}^N)$ for each $r\!\in\![2,2^*]$, and Proposition \ref{6443ew}, we also deduce that
\begin{align}\nonumber
\lim_{\varepsilon\to 0}\lim_{k\to +\infty}\! \left|\int_{B_R}\! a(x)|u_k|^q\phi_\varepsilon dx
\right| &\leq
\|a\|_{L^\infty_{\mathrm{loc}}(\mathbb{R}^N)}
\lim_{\varepsilon\to 0}\lim_{k\to +\infty}\!\int_{B_R}\! |u_k|^q|\phi_\varepsilon| dx \\ \nonumber
&\leq\|a\|_{L^\infty_{\mathrm{loc}}(\mathbb{R}^N)}
\lim_{\varepsilon\to 0}\lim_{k\to +\infty}\!\left(
\int_{B(x_j,\varepsilon)}\! |u_k|^{2^*}\!dx\!
\right)^{\!\!\frac{q}{2^*}}\!\!
\left(
\int_{B(x_j,\varepsilon)}\! |\phi_\varepsilon|^{\frac{2^*}{2^*\!-q}}dx\!\right)^{\!\!\!\frac{2^*\!-q}{2^*}} \\ \nonumber &\leq
\|a\|_{L^\infty_{\mathrm{loc}}(\mathbb{R}^N)}
\lim_{\varepsilon\to 0}\lim_{k\to +\infty}\!
\left(\int_{\mathbb{R}^N}\! |u_k|^{2^*}\! dx\! \right)^{\!\!\frac{q}{2^*}}\!\!
\left(\mathcal{C}_5\, \varepsilon^N\! \right)^{\!\frac{2^*\!-q}{2^*}} \\ \nonumber &\leq
\mathcal{C}_{6} \|a\|_{L^\infty_{\mathrm{loc}}(\mathbb{R}^N)}
\lim_{\varepsilon\to 0}\lim_{k\to +\infty} \mathcal{S}^{-\frac{q}{2}} \varepsilon^{\frac{N(2^*\!-q)}{2^*}} \|u_k\|^q \\ \label{jsue8usaa} &\leq \mathcal{C}_7 \lim_{\varepsilon\to 0}\lim_{k\to +\infty} \varepsilon^{\frac{N(2^*\!-q)}{2^*}}\!=0,
\end{align}
where $\mathcal{C}_5$, $\mathcal{C}_6$ and $\mathcal{C}_7$ are positive constants independent of $k\!\in\!\mathbb{N}$ and $\varepsilon>0$. Moreover, using the fact that $V\!\in\!L^\infty_{\mathrm{loc}}(\mathbb{R}^N)$, it follows again from Hölder inequality with conjugate exponents $\frac{2^*}{2}\!>\!1$ and $\frac{2^*}{2^*\!-2}\!>\!1$, the continuous embedding $X\!\hookrightarrow\! L^r(\mathbb{R}^N)$ for each $r\!\in\![2,2^*]$, and Proposition \ref{6443ew} that
\begin{align}\nonumber
\lim_{\varepsilon\to 0}\lim_{k\to +\infty}\!\left|
\int_{B_R}\! V(x)|u_k|^2\phi_\varepsilon dx
\right| &\leq \|V\|_{L^\infty_{\mathrm{loc}}(\mathbb{R}^N)}
\lim_{\varepsilon\to 0}\lim_{k\to +\infty}\!\int_{B_R}\!|u_k|^2 |\phi_\varepsilon| dx \\ \nonumber
&\leq \|V\|_{L^\infty_{\mathrm{loc}}(\mathbb{R}^N)}
\lim_{\varepsilon\to 0}\lim_{k\to +\infty}\! \left(\int_{B(x_j,\varepsilon)}\! |u_k|^{2^*}\!dx\!
\right)^{\!\!\frac{2}{2^*}}\!\!
\left(\int_{B(x_j,\varepsilon)}\! |\phi_\varepsilon|^{\frac{2^*}{2^*\!-2}}dx\!
\right)^{\!\!\!\frac{2^*\!-2}{2^*}} \\ \nonumber &\leq \mathcal{C}_8
\|V\|_{L^\infty_{\mathrm{loc}}(\mathbb{R}^N)}
\lim_{\varepsilon\to 0}\lim_{k\to +\infty}\mathcal{S}^{-1} \varepsilon^{\frac{N(2^*\!-2)}{2^*}} \|u_k\|^2 \\ \label{85747uuudd1200} &\leq\mathcal{C}_9
\lim_{\varepsilon\to 0}\lim_{k\to +\infty} \varepsilon^{2}\!=0,
\end{align}
where $\mathcal{C}_8$ and $\mathcal{C}_9$ are positive constants independent of $k\!\in\!\mathbb{N}$ and $\varepsilon>0$. Consequently, by Lions Concentration Compactness Principle,
$$\int_{B_R}\! |\nabla u_k|^2 \phi_{\varepsilon} dx
\to\!
\int_{B_R}\! \phi_{\varepsilon} d\mu \quad  \hbox{and} \quad \int_{B_R}\! |u_k|^{2^*}\! \phi_{\varepsilon} dx
\to\!
\int_{B_R}\! \phi_{\varepsilon} d\nu,\ \text{as } k\!\to\! +\infty.$$

\noindent The previous estimates, together with (\ref{ajdu7wyah}), (\ref{e848uei2213}), (\ref{jsue8usaa}) and (\ref{85747uuudd1200}), yield that \begin{align}\nonumber
0&= \lim_{\varepsilon\to 0}
\lim_{k\to +\infty}\!
\left[\!
\left(\alpha_1\!+\alpha_2\|\nabla u_k\|_2^{2\sigma}\right)\!
\int_{B_R}\! |\nabla u_k|^2\phi_{\varepsilon}dx
-\!
\int_{B_R}\! |u_k|^{2^*}\! \phi_{\varepsilon}dx\right] \\ \nonumber &\geq
\lim_{\varepsilon\to 0}
\lim_{k\to +\infty}\!
\left[
\alpha_1\!
\int_{B_R}\! |\nabla u_k|^2\phi_{\varepsilon}dx
-\!
\int_{B_R}\! |u_k|^{2^*}\!\phi_{\varepsilon}dx
\right] \\ \nonumber & =
\lim_{\varepsilon\to 0}\!
\left[\alpha_1\!\int_{B_R}\! \phi_{\varepsilon}d\mu
-\!
\int_{B_R}\!\phi_{\varepsilon}d\nu
\right] \!\geq  \alpha_1 \mu_j -  \nu_j,
\end{align}
which implies that $\nu_j\!\geq\alpha_1\mu_j$, for any $j\!\in\!\tilde{J}$. A straightforward calculation, relying on $\mu_j\!\geq \mathcal{S}_2 (\nu_j)^{\frac{2}{2^*}}$\!, shows that \begin{equation}\label{8577ysha1}
\mu_j\!\geq
\alpha_1^{\frac{2}{2^*\!-2}}
\mathcal{S}_2^{\frac{2^*}{2^*\!-2}}\!.
\end{equation}
On the other hand, using again (\ref{ajdu7wyah}), (\ref{e848uei2213}), (\ref{jsue8usaa}) and (\ref{85747uuudd1200}), we observe that
\begin{align}\nonumber
0&= \lim_{\varepsilon\to 0}
\lim_{k\to +\infty}\!
\left[\!
\left(\alpha_1\!+\alpha_2\|\nabla u_k\|_2^{2\sigma}\right)\!
\int_{B_R}\! |\nabla u_k|^2\phi_{\varepsilon}dx
-\!
\int_{B_R}\!|u_k|^{2^*}\! \phi_{\varepsilon}dx \right] \\ \nonumber &\geq
\lim_{\varepsilon\to 0}
\lim_{k\to +\infty}\!
\left[\alpha_2\!\left(  \int_{\mathbb{R}^N}\!|\nabla u_k|^2 \phi_{\varepsilon} dx \!\right)^{\!\!\sigma}\! \int_{B_R}\!|\nabla u_k|^2\phi_{\varepsilon}dx
-\!
\int_{B_R}\! |u_k|^{2^*}\!\phi_{\varepsilon}dx
\right] \\ \nonumber &\geq
\lim_{\varepsilon\to 0}\!
\left[\alpha_2\!\left(  \int_{B_R}\! \phi_{\varepsilon} d\mu \!\right)^{\!\!\sigma}\! \int_{B_R}\!\phi_{\varepsilon}d\mu
-\!
\int_{B_R}\!\phi_{\varepsilon}d\nu
\right] \!\geq  \alpha_2 \mu_j^{\sigma+1} \! -\nu_j,
\end{align}
which implies that $\nu_j\!\geq\alpha_2 \mu_j^{\sigma+1}$\!, for any $j\!\in\!\tilde{J}$. Now, by using the fact that $\mu_j\!\geq\mathcal{S}_2 (\nu_j)^{\frac{2}{2^*}}$\!, we obtain
\begin{align}\label{8uhdht363wcv}
\mu_j\!\geq
\alpha_2^{\frac{2}{2^*\!-2(\sigma+1)}} \mathcal{S}_2^{\frac{2^*}{2^*\!-2(\sigma+1)}}\!.
\end{align}
Furthermore, by applying the same ideas discussed above, we have
\begin{align}\nonumber
0&= \lim_{\varepsilon\to 0}
\lim_{k\to +\infty}\!
\left[\!
\left(\alpha_1\! +\alpha_2\|\nabla u_k\|_2^{2\sigma}\right)\!
\int_{B_R}\!|\nabla u_k|^2\phi_{\varepsilon}dx
-\!
\int_{B_R}\! |u_k|^{2^*}\! \phi_{\varepsilon}dx \right] \\ \label{ur847eu2} &\geq \alpha_1 \mu_j\! + \alpha_2 \mu_j^{\sigma+1}\! - \nu_j.
\end{align}
Thus, taking into account that $(u_k)\!\subset\! \mathcal{N}_{\lambda}^{-}$ is a Palais-Smale sequence and $V(x)\!\geq\!\mathcal{V}_0\!>0$, it follows that
\begin{align}\nonumber
c_{\mathcal{N}_{\lambda}^{-}}
&= \lim_{k\to+\infty}\!
\left[
J_\lambda(u_k)-\frac{1}{q}J'_\lambda(u_k)u_k
\right] \\ \nonumber &= \lim_{k\to+\infty}\!
\left[\!
\left(\!\frac{1}{2}-\frac{1}{q}\!\right)\!\|u_k\|^2
\!+\!\left(\!\frac{1}{2(\sigma+1)}-\frac{1}{q}\!\right)\alpha_2\|\nabla u_k\|_2^{2(\sigma+1)}\!
+\! \left(\!\frac{1}{q}-\frac{1}{2^*}\!\!\right) \!\|u_k\|_{2^*}^{2^*}\!\right] \\ \nonumber &\geq
\left(\!\frac{1}{2}-\frac{1}{q}\!\right)
\alpha_1\!\lim_{k\to+\infty}\!\|\nabla u_k\|_2^2+\!\left(\!\frac{1}{2(\sigma+1)}-\frac{1}{q}\!\right) \alpha_2\!\lim_{k\to+\infty}\!
\|\nabla u_k\|_2^{2(\sigma+1)}
\!+\! \left(\!\frac{1}{q}-\frac{1}{2^*}\!\!\right) \!\lim_{k\to+\infty}\!
\|u_k\|_{2^*}^{2^*}.
\end{align}
Using (\ref{akska89912}), we get
\begin{align}\nonumber
c_{\mathcal{N}_{\lambda}^{-}} &\geq
\left(\!\frac{1}{2}-\frac{1}{q}\!\right)\alpha_1\!\!
\left(\! \|\nabla u\|_2^2+\sum_{j\in \tilde{J}}\mu_j \delta_{x_j} \!\!\right)\!+\!\left(\!\frac{1}{2(\sigma+1)}-\frac{1}{q}\!\right) \alpha_2\!\!
\left(\!\|\nabla u\|_2^2+\sum_{j\in \tilde{J}}\mu_j \delta_{x_j}
\!\!\right)^{\!\!\sigma+1}\! +\! \left(\!\frac{1}{q}-\frac{1}{2^*}\!\!\right)\!\!
\left(\!
\|u\|_{2^*}^{2^*}\!+\sum_{j\in \tilde{J}}\nu_j \delta_{x_j}\!\!
\right) \\ \nonumber &\geq
\left(\!\frac{1}{2}-\frac{1}{q}\!\right)\alpha_1\mu_j +\!\left(\!\frac{1}{2(\sigma+1)}-\frac{1}{q}\!\right)\alpha_2\mu_j^{\sigma+1}\!+\!\left(\!\frac{1}{q}-\frac{1}{2^*}\!\!\right)\! \nu_j.
\end{align}
The last inequality together with estimates (\ref{8577ysha1}), (\ref{8uhdht363wcv}) and (\ref{ur847eu2}) ensures that
\begin{align}\nonumber
c_{\mathcal{N}_{\lambda}^{-}}
&\geq
\left(\!\frac{1}{2}-\frac{1}{q}\!\right)\alpha_1\mu_j+\!\left(\!\frac{1}{2(\sigma+1)}-\frac{1}{q}\!\right)\alpha_2\mu_j^{\sigma+1}\! +\!\left(\!\frac{1}{q}-\frac{1}{2^*}\!\!\right)\!\left[ \alpha_1\mu_j\!+\alpha_2\mu_j^{\sigma+1} \right] \\ \nonumber &=
\left(\!\frac{2^*\!-2}{2^*2}\!\right)\alpha_1\mu_j
+\!\left(\!\frac{2^*\!-2(\sigma+1)}{2^*2(\sigma+1)}\!\right)\alpha_2\mu_j^{\sigma+1} \\ \nonumber &= \underbrace{\frac{1}{N}(\alpha_1\mathcal{S}_2)^{\!\frac{N}{2}} \!+\!\left(\!\frac{2^*\!-2(\sigma+1)}{2^*2(\sigma+1)}\!\right)
\alpha_2^{\frac{2^*}{2^*\!-2(\sigma+1)}}
\mathcal{S}_2^{\frac{2^*\!(\sigma+1)}{2^*\!-2(\sigma+1)}}}_{c_*},
\end{align}
which is a contradiction with $c_{\mathcal{N}_{\lambda}^{-}}\!< c_*$. We conclude that $\nu_j=0$, that is, $\tilde{J} = \emptyset$. This shows that equation (\ref{283ury3w1}) holds. We now aim to prove that
\begin{equation}\label{5555555555}
\lim_{k\to +\infty}\! \int_{\mathbb{R}^N\backslash B_R}\!|u_k|^{2^*}\!dx=\! \int_{\mathbb{R}^N\backslash B_R}\!|u|^{2^*}\!dx.
\end{equation}
Here, we define that $\mathbb{R}^N\backslash B_R:=\!\{x\!\in\!\mathbb{R}^N\!\!: |x|> R\}$. Note that for $R>0$, we define
\begin{align}\label{firu8855ddd}
\mu_\infty :=\! \lim_{R\to +\infty}\limsup_{k\to +\infty}\! \int_{|x|> R}\! |\nabla u_k|^2 dx \quad \hbox{and} \quad
\nu_\infty
:=\! \lim_{R\to +\infty}\limsup_{k\to +\infty}\! \int_{|x|> R}\!|u_k|^{2^*}\!dx.
\end{align}
By Proposition 2 of \cite{chabrowski1995}, we deduce that $\mu_\infty$ and $\nu_\infty$ satisfy
\begin{align}\label{tiru85uru120}
\limsup_{k\to+\infty}\! \int_{\mathbb{R}^N}\!|\nabla u_k|^2 dx =\!\int_{\mathbb{R}^N}\! d\mu +\mu_\infty  \quad \hbox{and} \quad
\limsup_{k\to +\infty}\! \int_{\mathbb{R}^N}\! |u_k|^{2^*}\!dx =\!\int_{\mathbb{R}^N}\! d\nu + \nu_\infty,
\end{align}
with $\mu_\infty\!\geq \mathcal{S}_2\nu_\infty^{\frac{2}{2^*}}$\!. As in the previous case, we define a new cutoff function $\chi_R\!\in\! C^\infty(\mathbb{R}^N)$ given by
\[
\chi_R(x)=\!
\begin{cases}
1, & \hbox{if}\ |x|>R,\\
0, & \hbox{if}\ |x|<\frac{R}{2},
\end{cases}
\] where $0\!\leq\! \chi_R(x)\!\leq\! 1$ and $|\nabla\chi_R|\!\leq \!\frac{2}{R}$. A simple calculation ensures that $(u_k\chi_R)$ is a bounded sequence in $H^1(\mathbb{R}^N)$. Now, by using the fact that $(u_k)\!\subset\! \mathcal{N}_{\lambda}^{-}$ is a Palais-Smale sequence, we have $J_{\lambda}(u_k)\!\to c_{\mathcal{N}_{\lambda}^{-}}$ and $J'_{\lambda}(u_k)\!\to 0$, as $k\!\to\! +\infty$. Combining this fact with the same ideas discussed in (\ref{ajdu7wyah}) and $\int_{\mathbb{R}^N}\! V(x)|u_k|^2\chi_R dx\!\geq\! 0$, we find that
\begin{align}\nonumber
0 &= \lim_{R\to +\infty}\lim_{k\to+\infty}\,
\langle J'_{\lambda}(u_k),u_k\chi_R\rangle\\ \nonumber &  =\lim_{R\to +\infty}\lim_{k\to+\infty}\!
\left[\!
\left(\alpha_1\!+\alpha_2\|\nabla u_k\|_2^{2\sigma}\right)\! \int_{\mathbb{R}^N}\!|\nabla u_k|^2\chi_R dx
+\!\left(\alpha_1\!+\alpha_2\|\nabla u_k\|_2^{2\sigma}\right)\!
\int_{\mathbb{R}^N}\! u_k\nabla u_k \nabla\chi_R dx \right. \\ \nonumber & \left. \quad\quad\quad\quad\quad\quad \ \, +\! \int_{\mathbb{R}^N}\! V(x)|u_k|^2\chi_R dx
-\lambda\! \int_{\mathbb{R}^N}\! a(x)|u_k|^{q}\chi_R dx
-\!\int_{\mathbb{R}^N}\! |u_k|^{2^*}\chi_R dx
\right]\!.
\\ \nonumber &  \geq\! \lim_{R\to +\infty}\lim_{k\to+\infty}\!
\left[\!
\left(\alpha_1\!+\alpha_2\|\nabla u_k\|_2^{2\sigma}\right)\! \int_{\mathbb{R}^N}\!|\nabla u_k|^2\chi_R dx
+\!\left(\alpha_1\!+\alpha_2\|\nabla u_k\|_2^{2\sigma}\right)\!
\int_{\mathbb{R}^N}\! u_k\nabla u_k \nabla\chi_R dx \right. \\ \label{123457ytt} & \left. \quad\quad\quad\quad\quad\quad \ \, -\lambda\! \int_{\mathbb{R}^N}\! a(x)|u_k|^{q}\chi_R dx
-\!\int_{\mathbb{R}^N}\! |u_k|^{2^*}\chi_R dx
\right]\!.
\end{align}
At this stage, using the Cauchy-Schwarz inequality, Hölder inequality and the fact that $\|\nabla u_k\|_2\!\leq \mathcal{C}_2$, we get
\begin{align}\nonumber
\left(\alpha_1\!+\alpha_2\|\nabla u_k\|_2^{2\sigma}\right)\!\left|
\int_{\mathbb{R}^N}\! u_k\nabla u_k \nabla\chi_R dx
\right| &\leq
\left(\alpha_1\!+\alpha_2\|\nabla u_k\|_2^{2\sigma}\right)\!
\int_{\mathbb{R}^N}\!|u_k| |\nabla u_k||\nabla\chi_R| dx \\ \nonumber
&\leq \tilde{\mathcal{C}}\!
\left(\int_{\mathbb{R}^N}\! |\nabla u_k|^2 dx\!\right)^{\!\!\frac{1}{2}}\!\!
\left(\int_{\mathbb{R}^N}\!|\nabla\chi_R|^2 |u_k|^2dx\!\right)^{\!\!\frac{1}{2}} \\ \nonumber
&\leq \tilde{\mathcal{C}}_0\! \left(\int_{\frac{R}{2}\leq |x|\leq R}\! |\nabla\chi_R|^2 |u_k|^2dx\!\right)^{\!\!\frac{1}{2}}\!,
\end{align}
where $\mathcal{C}_2$, $\tilde{\mathcal{C}}$ and $\tilde{\mathcal{C}}_0$ are positive constants independent of $k\!\in\!\mathbb{N}$ and $R>0$. By applying Hölder inequality with conjugate exponents $\frac{2^*}{2}\!>\!1$ and $\frac{2^*}{2^*\!-2}\!>\!1$, together with the Dominated Convergence Theorem, we get
\begin{align}\nonumber
\lim_{R\to +\infty}\limsup_{k\to +\infty}\left(\alpha_1\!+\alpha_2\|\nabla u_k\|_2^{2\sigma}\right)\! \left|
\int_{\mathbb{R}^N}\! u_k\nabla u_k \nabla\chi_R dx
\right| &\leq \lim_{R\to +\infty}\limsup_{k\to +\infty}\,
\tilde{\mathcal{C}}_0\!
\left(\int_{\frac{R}{2}\leq |x|\leq R}\! |\nabla \chi_R|^2 |u_k|^2 dx\!\right)^{\!\!\frac{1}{2}} \nonumber \\
&\leq \lim_{R\to +\infty} \tilde{\mathcal{C}}_0\!
\left(\int_{\frac{R}{2}\leq |x|\leq R}\! |\nabla \chi_R|^N dx\!\right)^{\!\!\frac{1}{N}}\!\!
\left(\int_{\frac{R}{2}\leq |x|\leq R}\! |u|^{2^*}\! dx\!\right)^{\!\!\frac{1}{2^*}} \nonumber \\ \label{fi88888888}
&\leq \lim_{R\to +\infty} \tilde{\mathcal{C}}_1\!
\left(\int_{|x|\geq \frac{R}{2}}\! |u|^{2^*}\!dx\!\right)^{\!\!\frac{1}{2^*}}\!= 0.
\end{align}
Using the same ideas discussed in (\ref{jsue8usaa}), we conclude that
\begin{equation}\label{8473yeye10}
\lim_{R\to+\infty}\limsup_{k\to +\infty}\!
\int_{\mathbb{R}^N}\! a(x)|u_k|^q \chi_R dx =0.
\end{equation}
Moreover, by using (\ref{firu8855ddd}), we have
\begin{align}\nonumber
&\ \ \ \  \lim_{R\to +\infty}\limsup_{k\to +\infty} \left(\alpha_1\! +\alpha_2\|\nabla u_k\|_2^{2\sigma}\right)\!
\int_{\mathbb{R}^N}\!|\nabla u_k|^2 \chi_{R} dx \\ \nonumber
&\geq \lim_{R\to +\infty}\limsup_{k\to +\infty}\!
\left[\alpha_1\! \int_{\mathbb{R}^N}\!|\nabla u_k|^2 \chi_R dx +\alpha_2\!\left(\int_{\mathbb{R}^N}\! |\nabla u_k|^2 \chi_R dx\!\right)^{\!\!\sigma}\! \int_{\mathbb{R}^N}\! |\nabla u_k|^2 \chi_R dx\right] \nonumber \\
&\geq \alpha_1\! \lim_{R\to +\infty}\limsup_{k\to+\infty}\! \int_{|x|>R}\! |\nabla u_k|^2 dx
+ \alpha_2\! \lim_{R\to +\infty}\limsup_{k\to +\infty}\!\left(\int_{|x|>R} \! |\nabla u_k|^2 dx\!\right)^{\!\!\sigma}\! \int_{|x|>R}\!|\nabla u_k|^2 dx  \nonumber \\ \label{tu48ueu12345}
&= \alpha_1\mu_\infty\! + \alpha_2\mu_\infty^{\sigma+1}\!,
\end{align}
and
\begin{align}\label{38747yrtgde}
\lim_{R\to +\infty}\limsup_{k\to +\infty}\!\int_{\mathbb{R}^N}\! |u_k|^{2^*}\chi_R dx
=\!\lim_{R\to +\infty}\limsup_{k\to +\infty}\! \int_{|x|\geq \frac{R}{2}}\! |u_k|^{2^*}\chi_R dx \leq\! \lim_{R\to +\infty}\limsup_{k\to +\infty}\!\int_{|x|\geq \frac{R}{2}}\! |u_k|^{2^*}\!dx  = \nu_\infty.
\end{align}
From estimates (\ref{123457ytt}), (\ref{fi88888888}), (\ref{8473yeye10}), (\ref{tu48ueu12345}) and (\ref{38747yrtgde}), we mention
\begin{align}\nonumber
\alpha_1\mu_\infty\!+ \alpha_2\mu_\infty^{\sigma+1}\!\leq\! \lim_{R\to +\infty}\limsup_{k\to+\infty}
\left(\alpha_1\!+\alpha_2\|\nabla u_k\|_2^{2\sigma}\right)\! \int_{\mathbb{R}^N}\!|\nabla u_k|^2\chi_R dx= \!\lim_{R\to +\infty}\limsup_{k\to+\infty}
\!\int_{\mathbb{R}^N}\! |u_k|^{2^*}\chi_R dx \leq \nu_\infty.
\end{align}
It is not difficult to verify that $\nu_\infty\!\geq \alpha_1\mu_\infty$ and $\nu_\infty\!\geq \alpha_2\mu_\infty^{\sigma+1}$. Suppose by contradiction that $\nu_\infty\neq 0$. In view of $\mu_\infty\!\geq \mathcal{S}_2\nu_\infty^{\frac{2}{2^*}}$\!, we obtain that
\begin{align}\label{387eundnd098}
\mu_\infty\!\geq
\alpha_1^{\frac{2}{2^*\!-2}}
\mathcal{S}_2^{\frac{2^*}{2^*\!-2}} \quad \hbox{and} \quad  \mu_\infty\!\geq
\alpha_2^{\frac{2}{2^*\!-2(\sigma+1)}} \mathcal{S}_2^{\frac{2^*}{2^*\!-2(\sigma+1)}}\!.
\end{align}
In view of $(u_k)\!\subset\! \mathcal{N}_{\lambda}^{-}$ is a Palais-Smale sequence and taking into account (\ref{tiru85uru120}), we deduce that
\begin{align}\nonumber
c_{\mathcal{N}_{\lambda}^{-}}
&= \lim_{k\to+\infty}\!
\left[
J_\lambda(u_k)-\frac{1}{q} J'_\lambda(u_k)u_k
\right] \\ \nonumber &\geq
\left(\!\frac{1}{2}-\frac{1}{q}\!\right)
\alpha_1\! \lim_{k\to+\infty}\!\|\nabla u_k\|_2^2
+\!\left(\!\frac{1}{2(\sigma+1)}-\frac{1}{q}\!\right) \alpha_2\!\lim_{k\to+\infty}\!
\|\nabla u_k\|_2^{2(\sigma+1)}
\!+\! \left(\!\frac{1}{q}-\frac{1}{2^*}\!\!\right)\! \lim_{k\to+\infty}\! \|u_k\|_{2^*}^{2^*} \\ \nonumber &\geq\left(\!\frac{1}{2}-\frac{1}{q}\!\right)\alpha_1\!\left(\int_{\mathbb{R}^N}\!d\mu + \mu_\infty\!\right)
\!+\!\left(\!\frac{1}{2(\sigma+1)}-\frac{1}{q}\!\right)\alpha_2\! \left(\int_{\mathbb{R}^N}\! d\mu + \mu_\infty\!\right)^{\!\!\sigma+1}\!+\!\left(\!\frac{1}{q}-\frac{1}{2^*}\!\!\right)\!\!\left(\int_{\mathbb{R}^N}\! d\nu + \nu_\infty\!\right) \\ \nonumber &\geq
\left(\!\frac{1}{2}-\frac{1}{q}\!\right)\alpha_1\mu_\infty
+\!\left(\!\frac{1}{2(\sigma+1)}-\frac{1}{q}\!\right)\alpha_2\mu_\infty^{\sigma+1}\!+\!\left(\!\frac{1}{q}-\frac{1}{2^*}\!\!\right)\!\nu_\infty.
\end{align}
It follows from estimate (\ref{387eundnd098}) that
\begin{align}\nonumber
c_{\mathcal{N}_{\lambda}^{-}} &\geq
\left(\!\frac{1}{2}-\frac{1}{q}\!\right)\alpha_1\mu_\infty
+\!\left(\!\frac{1}{2(\sigma+1)}-\frac{1}{q}\!\right)\alpha_2\mu_\infty^{\sigma+1}\! +\!\left(\!\frac{1}{q}-\frac{1}{2^*}\!\!\right)\!\left[ \alpha_1\mu_\infty\!+\alpha_2\mu_\infty^{\sigma+1}\right] \\ \nonumber &\geq
\left(\!\frac{2^*\!-2}{2^*2}\!\right)\alpha_1\mu_\infty
+\!\left(\!
\frac{2^*\!-2(\sigma+1)}{2^*2(\sigma+1)}\!\right) \alpha_2\mu_\infty^{\sigma+1}
\\ \nonumber &\geq \underbrace{\frac{1}{N}(\alpha_1\mathcal{S}_2)^{\!\frac{N}{2}}\!+\!\left(\!\frac{2^*\!-2(\sigma+1)}{2^*2(\sigma+1)}\!\right)
\alpha_2^{\frac{2^*}{2^*\!-2(\sigma+1)}}
\mathcal{S}_2^{\frac{2^*\!(\sigma+1)}{2^*\!-2(\sigma+1)}}}_{c_*},
\end{align}
which is a contradiction due to the fact that $c_{\mathcal{N}_{\lambda}^{-}}\!<c_*$. This proves that $\nu_\infty\!=0$. As a product, we have that (\ref{5555555555}) holds. Hence,
\begin{align}\nonumber
\lim_{k\to +\infty}\! \int_{\mathbb{R}^N}\! |u_k|^{2^*}\!dx
=\!\int_{\mathbb{R}^N}\! |u|^{2^*}\!dx.
\end{align}
Now, by using the fact that $u_k\rightharpoonup u$ in $X$, the Brezis-Lieb Lemma proves that $u_k\to u$ in $L^{2^*}\!(\mathbb{R}^N)$. Moreover, by Proposition \ref{243545642edu}, we get $u_k\to u$ in $L^q(\mathbb{R}^N)$. Let $v_k:=u_k-u$. Once again by using that  $(u_k)$ is a Palais-Smale sequence for $J_\lambda$, we have
\[
\left\langle J_\lambda'(u_k),v_k\right\rangle=o_k(1).
\]
This implies that
\begin{equation}\label{laer45}
o_k(1)
=
\left(\alpha_1+\alpha_2\|\nabla u_k\|_2^{2\sigma}\right)\!
\int_{\mathbb{R}^N}\!
\nabla u_k \nabla v_k dx +\!
\int_{\mathbb{R}^N}\!
V(x)u_kv_k dx -\lambda\!
\int_{\mathbb{R}^N}\!
a(x)|u_k|^{q-2}u_kv_k dx-\!
\int_{\mathbb{R}^N}\!
|u_k|^{2^*\!-2}u_kv_k dx.
\end{equation}
From now on, by using the fact that $u_k\to u$ in $L^{2^*}\!(\mathbb{R}^N)$, H\"older
inequality, we ensure that
\begin{equation}\label{ut857e}
\left|\int_{\mathbb{R}^N} \!
|u_k|^{2^*\!-2}u_kv_k dx
\right|
\!\leq\!
\|u_k\|_{2^*}^{2^*\!-1}\|v_k\|_{2^*}\!\to 0, \, \hbox{as}\ k\!\to\!+\infty.
\end{equation}
Furthermore, by hypothesis \textit{($B_1$)} and H\"older inequality with conjugate exponents $\frac{2^*}{q}$, $\frac{2^*}{2^*\!-q}$ and $2^*$\!, we mention that
\begin{equation}\label{euu37w22}
\left|\int_{\mathbb{R}^N}\!
a(x)|u_k|^{q-2}u_kv_k dx
\right| \leq\!
\left(
\int_{\mathbb{R}^N}\!
|a(x)|^{\frac{2^*}{2^*\!-q}}dx\!
\right)^{\!\!\frac{2^*\!-q}{2^*}}\!
\|u_k\|_{2^*}^{q-1}
\|v_k\|_{2^*}\! \to 0,  \, \hbox{as}\ k\!\to\!+\infty.
\end{equation}
On the other hand, since $u_k\rightharpoonup u$ in $X$, we obtain
\begin{equation}\label{a2345678}
\int_{\mathbb{R}^N}\!
\nabla u \nabla v_k\,dx=o_k(1) \quad \hbox{and} \quad \int_{\mathbb{R}^N}\!
V(x)uv_k\,dx=o_k(1).
\end{equation}
Notice also that $(u_k)$ is bounded in $X$. Hence,
\[
\alpha_1+\alpha_2\|\nabla u_k\|_2^{2\sigma}
\]
is bounded. It follows from
(\ref{laer45}), (\ref{ut857e}), (\ref{euu37w22}) and (\ref{a2345678}) that
\[
\begin{aligned}
o_k(1)
=
\left(\alpha_1+\alpha_2\|\nabla u_k\|_2^{2\sigma}\right)\!
\|\nabla v_k\|_2^2
+\!
\int_{\mathbb{R}^N}\!
V(x)|v_k|^2 dx
+o_k(1).
\end{aligned}
\]
Consequently,
\begin{equation}\nonumber
\left(\alpha_1+\alpha_2\|\nabla u_k\|_2^{2\sigma}\right)\!
\|\nabla v_k\|_2^2
+\!\int_{\mathbb{R}^N}\!
V(x)|v_k|^2 dx=o_k(1).
\end{equation}
It is easy to see that $\alpha_1+\alpha_2\|\nabla u_k\|_2^{2\sigma}\!
\geq \alpha_1>0$. This fact proves that
\[\|v_k\|^{2}\! =\alpha_1\|\nabla v_k\|_2^2
+\!\int_{\mathbb{R}^N}\!
V(x)|v_k|^2 dx \to 0, \, \hbox{as}\ k\!\to\!+\infty.
\]
Therefore, $u_k\to u$ in $X$ as $k\!\to\!+\infty$. This completes the proof.
\end{proof}

\begin{proposition}\label{far533a}
Suppose that ($M_0$), ($A_0$), ($B_0$), ($B_1$), ($V_1$) and ($V_2$) hold. Then,
\begin{equation}\nonumber
\lim_{\lambda\to +\infty} c_{\mathcal{N}_\lambda^-} = 0.
\end{equation}
In particular, there exists $\lambda^{*}>0$ such that $c_{\mathcal{N}_{\lambda}^{-}}< c_*$ for every $\lambda>\lambda^{*}$, where the constant $c_*$ defined in Lemma \ref{critico1} does not depend on $\lambda>0$.
\end{proposition}
\begin{proof}
Let $w\!\in\! X\backslash\{0\}$ be arbitrary and fixed. By Proposition \ref{q76v}, for each $\lambda>0$ there exists a unique $t_\lambda\!:=\!t_\lambda^{n,-}(w)\!\in\!(0,+\infty)$ such that
\begin{equation}\nonumber
J_\lambda(t_\lambda w)=\displaystyle\max_{t\geq 0} J_\lambda(tw).
\end{equation}
Now,  by using the fact that  $t_\lambda w\!\in\!\mathcal{N}_\lambda$, it follows that $J_\lambda'(t_\lambda w)(t_\lambda w)=0$, that is,
\begin{equation}\label{aldjue88a}
t_\lambda^2\|w\|^2+\alpha_2 t_\lambda^{2(\sigma+1)}\|\nabla w\|_2^{2(\sigma+1)}=\lambda t_\lambda^q\|w\|_{q,a}^q+t_\lambda^{2^*}\|w\|_{2^*}^{2^*}.
\end{equation}
First, we claim that the family $\{t_\lambda\}_{\lambda>0}$ is bounded in $\mathbb{R}$. Indeed, suppose by contradiction that there exists a sequence $\lambda_k\!\to\!+\infty$ such that $t_{\lambda_k}\!\to\!+\infty$ as $k\!\to\!+\infty$. From \eqref{aldjue88a}, we get
\begin{equation}\nonumber
t_{\lambda_k}^2\|w\|^2+\alpha_2 t_{\lambda_k}^{2(\sigma+1)}\|\nabla w\|_2^{2(\sigma+1)}\geq t_{\lambda_k}^{2^*}\|w\|_{2^*}^{2^*}.
\end{equation}
Now,  by using the fact that  $2(\sigma+1)<2^*$, the left-hand side is of order $O(t_{\lambda_k}^{2(\sigma+1)})$ as $t_{\lambda_k}\!\to\!+\infty$, while the right-hand side is of order $O(t_{\lambda_k}^{2^*})$, which is impossible because $2(\sigma+1)<2^*$. This contradiction shows that $\{t_\lambda\}_{\lambda>0}$ is bounded. As a consequence, there exists a subsequence $\lambda_k\!\to\!+\infty$ such that $t_{\lambda_k}\!\to t\geq 0$, as $k\!\to\!+\infty$. Now, we claim that $t=0$. Indeed, suppose by contradiction that $t>0$. In view of \eqref{aldjue88a}, we obtain
\begin{equation}\nonumber
t_{\lambda_k}^{2-q}\|w\|^2+\alpha_2 t_{\lambda_k}^{2(\sigma+1)-q}\|\nabla w\|_2^{2(\sigma+1)}=\lambda_k\|w\|_{q,a}^q+t_{\lambda_k}^{2^*-q}\|w\|_{2^*}^{2^*}.
\end{equation}
Since $q>2(\sigma+1)>2$, $q>2$ and $q<2^*$, the terms $t_{\lambda_k}^{2-q}$, $t_{\lambda_k}^{2(\sigma+1)-q}$ and $t_{\lambda_k}^{2^*-q}$ converge to $t^{2-q}$, $t^{2(\sigma+1)-q}$ and $t^{2^*-q}$, respectively, which are finite because $t>0$. Thus, the left-hand side converges to a finite value, while the right-hand side tends to $+\infty$, due to the fact that  $\lambda_k\|w\|_{q,a}^q\!\to\!+\infty$ as $k\!\to\!+\infty$. This contradiction proves that $t=0$, that is, $t_\lambda\!\to\!0$ as $\lambda\!\to\!+\infty$. At this stage, we observe from \eqref{aldjue88a} that
\begin{equation}\nonumber
\lambda t_\lambda^q\|w\|_{q,a}^q=t_\lambda^2\|w\|^2+\alpha_2 t_\lambda^{2(\sigma+1)}\|\nabla w\|_2^{2(\sigma+1)}-t_\lambda^{2^*}\|w\|_{2^*}^{2^*}.
\end{equation}
Therefore, using the definition of the energy functional $J_\lambda$ together with the last identity, we mention that
\begin{eqnarray}\nonumber
J_\lambda(t_\lambda w)\!\!\!\!\!&=&\!\!\!\!\!\dfrac{t_\lambda^2}{2}\|w\|^2+\dfrac{\alpha_2 t_\lambda^{2(\sigma+1)}}{2(\sigma+1)}\|\nabla w\|_2^{2(\sigma+1)}-\dfrac{\lambda t_\lambda^q}{q}\|w\|_{q,a}^q-\dfrac{t_\lambda^{2^*}}{2^*}\|w\|_{2^*}^{2^*}\\ \nonumber
&=&\!\!\!\!\!\left(\dfrac{1}{2}-\dfrac{1}{q}\right)t_\lambda^2\|w\|^2+\alpha_2\!\left(\dfrac{1}{2(\sigma+1)}-\dfrac{1}{q}\right)t_\lambda^{2(\sigma+1)}\|\nabla w\|_2^{2(\sigma+1)}\\ \label{764vide2}
& &\!\!\!\!\!+\left(\dfrac{1}{q}-\dfrac{1}{2^*}\right)t_\lambda^{2^*}\|w\|_{2^*}^{2^*}.
\end{eqnarray}
Since $2<2(\sigma+1)<q<2^*$, all the coefficients in \eqref{764vide2} are positive, namely
\begin{equation}\nonumber
\dfrac{q-2}{2q}>0,\qquad \alpha_2\dfrac{q-2(\sigma+1)}{2q(\sigma+1)}>0\qquad \hbox{and}\qquad \dfrac{2^*-q}{q2^*}>0.
\end{equation}
Thus, taking into account that $t_\lambda\!\to\!0$ as $\lambda\!\to\!+\infty$, we deduce from \eqref{764vide2} that
\begin{equation}\nonumber
\lim_{\lambda\to +\infty} J_\lambda(t_\lambda w)=0.
\end{equation}
Furthermore, we know that $c_{\mathcal{N}_\lambda^-}>0$, for every $\lambda>0$ (see Proposition \ref{quw747ywwesdd12}). Since $t_\lambda w\!\in\!\mathcal{N}_\lambda$, we obtain
\begin{equation}\nonumber
0<c_{\mathcal{N}_\lambda^-}\leq J_\lambda(t_\lambda w)\to 0,\ \hbox{as}\ \lambda\to +\infty.
\end{equation}
As a consequence, we conclude that
\begin{equation}\nonumber
\lim_{\lambda\to +\infty} c_{\mathcal{N}_\lambda^-}=0.
\end{equation}
Finally, since the constant $c_*>0$ defined in Lemma \ref{critico1} does not depend on $\lambda>0$, there exists $\lambda^{*}>0$ such that $c_{\mathcal{N}_{\lambda}^{-}}<c_*$ for every $\lambda>\lambda^{*}$. This completes the proof.
\end{proof}

\begin{proof}[Proof of Theorem \ref{001impor} completed]
From Propositions \ref{eduardo0101} and \ref{27wywywywa}, we know that $(u_k)\!\subset\! \mathcal{N}_{\lambda}^-$ is a Palais-Smale sequence at level $c_{\mathcal{N}_{\lambda}^{-}}$. Since the functional $J_\lambda$ is even and
\[
J_\lambda(|u|)=J_\lambda(u),\qquad J'(|u|)|u|=J'(u)u,\qquad J''(|u|)(|u|,|u|)=J''(u)(u,u),
\]
we may replace $u_k$ by $|u_k|$ and assume, without loss of generality, that the Palais-Smale sequence $(u_k)\!\subset\!\mathcal{N}_{\lambda}^-$ satisfies $u_k\!\geq\! 0$ in $\mathbb{R}^N$. Since $(u_k)$ is bounded in $X$, there exists $\widetilde{u}_{\lambda}\!\in\! X$ such that $u_k\!\rightharpoonup\!\widetilde{u}_{\lambda}$ in $X$, as $k\!\to\!+\infty$. Assuming that there exists $\lambda^{*}\!>0$ with $\lambda\!>\!\lambda^{*}$, it follows by Lemma \ref{critico1} and Proposition \ref{far533a} that, up to a subsequence, $u_k\!\to\!\widetilde{u}_{\lambda}$ in $X$ and $c_{\mathcal{N}_{\lambda}^{-}}\!=\!J_{\lambda}(\widetilde{u}_{\lambda})$. Therefore, problem (\ref{edu0123}) admits a nontrivial solution in $\mathcal{N}_{\lambda}$. Moreover, using the same ideas as in \cite[Theorem 5.1, Theorem 5.2 and Proposition 5.1]{ascro12}, we obtain $\widetilde{u}_{\lambda}\!\in\! C_{\mathrm{loc}}^{2,\eta}(\mathbb{R}^{N})$ for some $\eta\!\in\!(0,1)$. Since $u_k\!\geq\! 0$ in $\mathbb{R}^N$ and $u_k\!\to\!\widetilde{u}_{\lambda}$ in $X$, we deduce that $\widetilde{u}_{\lambda}\!\geq\! 0$ in $\mathbb{R}^N$. Furthermore, $\widetilde{u}_{\lambda}\!\not\equiv\! 0$, because $\|\widetilde{u}_{\lambda}\|\!\geq\!\mathcal{C}_4\!>\!0$ (see Proposition \ref{lipe}). In what follows, we show that $\widetilde{u}_{\lambda}$ is strictly positive in $\mathbb{R}^N$. Suppose, by contradiction, that there exists $x_0\!\in\!\mathbb{R}^N$ such that $\widetilde{u}_{\lambda}(x_0)\!=\!0$. Since $\widetilde{u}_{\lambda}\!\in\! C_{\mathrm{loc}}^{2,\eta}(\mathbb{R}^{N})$ and $\widetilde{u}_{\lambda}\!\geq\! 0$ in $\mathbb{R}^N$, we have that $x_0$ is a global minimum point of $\widetilde{u}_{\lambda}$. Let $R\!>\!0$ be such that $x_0\!\in\! B_R(0)$. Since $\widetilde{u}_{\lambda}$ is a weak solution of problem (\ref{edu0123}) in the bounded smooth domain $B_R(0)$, we may rewrite the equation in the form
\[
-\Delta \widetilde{u}_{\lambda}+c(x)\widetilde{u}_{\lambda}=0\quad \hbox{in}\ B_R(0),
\]
where
\[
c(x):=\frac{1}{m(\|\nabla \widetilde{u}_{\lambda}\|_2^2)}\Big(V(x)-\lambda a(x)|\widetilde{u}_{\lambda}|^{q-2}-|\widetilde{u}_{\lambda}|^{2^*-2}\Big).
\]
It is important to emphasize that the coefficient $c(x)$ is bounded from below on $B_R(0)$. Indeed, since $V\!\in\! L^\infty_{\mathrm{loc}}(\mathbb{R}^N)$ and $V(x)\!\geq\!\mathcal{V}_0\!>\!0$, since $a\!\in\! L^\infty(\mathbb{R}^N)$ and $\widetilde{u}_{\lambda}\!\in\! L^\infty_{\mathrm{loc}}(\mathbb{R}^N)$, and since $m(\|\nabla \widetilde{u}_{\lambda}\|_2^2)\!\geq\!\alpha_1\!>\!0$, we obtain
\[
c(x)\!\geq\!\frac{1}{m(\|\nabla \widetilde{u}_{\lambda}\|_2^2)}\Big(\mathcal{V}_0-\lambda\|a\|_{\infty}\|\widetilde{u}_{\lambda}\|_{\infty}^{q-2}-\|\widetilde{u}_{\lambda}\|_{\infty}^{2^*-2}\Big)\!\geq\!-\mathcal{C},
\]
for some constant $\mathcal{C}\!>\!0$ depending only on $R$. In particular, the operator $-\Delta+c(x)$ is uniformly elliptic with a bounded zero-order coefficient. Since $\widetilde{u}_{\lambda}\!\geq\! 0$ in $B_R(0)$ and $\widetilde{u}_{\lambda}(x_0)\!=\!0$, we have that $\widetilde{u}_{\lambda}$ attains its minimum at the interior point $x_0\!\in\! B_R(0)$. By applying the Strong Maximum Principle to the operator $-\Delta+c(x)$ on the bounded smooth domain $B_R(0)$, we conclude that $\widetilde{u}_{\lambda}\!\equiv\! 0$ in $B_R(0)$. By the arbitrariness of $R\!>\!0$, it follows that $\widetilde{u}_{\lambda}\!\equiv\! 0$ in $\mathbb{R}^N$, which contradicts the fact that $\widetilde{u}_{\lambda}\!\not\equiv\! 0$. Therefore, we conclude that $\widetilde{u}_{\lambda}(x)\!>\!0$ for all $x\!\in\!\mathbb{R}^N$. This ends the proof. \qed
\end{proof}

\begin{remark}\label{remark:nonnegative-sequence}
Since the functional $J_\lambda$ is even and $J_\lambda(|u|)=J_\lambda(u)$ for all $u\!\in\! X$, we choose the Palais-Smale sequence $(u_k)\!\subset\!\mathcal{N}_\lambda^-$ satisfying $u_k\!\geq\! 0$ in $\mathbb{R}^N$. Indeed, we replace $u_k$ by $|u_k|$ using the fact that $|\nabla |u_k||=|\nabla u_k|$ almost everywhere in $\mathbb{R}^N$. The last assertion implies that $|u_k|\!\in\!\mathcal{N}_\lambda^-$ whenever $u_k \in \mathcal{N}_\lambda$. More generally, for each Palais-Smale sequence $(u_k) \in \mathcal{N}_\lambda^-$, we obtain that $(|u_k|)$ is also a Palais-Smale sequence where $J_\lambda(|u_k|) = J_\lambda(u_k)$.
\end{remark}

\begin{remark}\label{remark:regularity-details}
We emphasize that the regularity result $\widetilde{u}_{\lambda}\!\in\! C_{\mathrm{loc}}^{2,\eta}(\mathbb{R}^{N})$ for some $\eta\!\in\!(0,1)$ is not merely a technical tool, but plays an essential role in the proof of positivity of the weak solution. Indeed, the Strong Maximum Principle requires that the solution be at least continuous, so that the set $\{\widetilde{u}_{\lambda}\!=\!0\}$ be well defined and the notion of interior minimum makes sense. Since weak solutions are naturally obtained only in the Sobolev space $X$, the regularity argument leading to $C_{\mathrm{loc}}^{2,\eta}(\mathbb{R}^{N})$ is important for our purposes. For the sake of completeness, we now describe in more detail how this regularity is achieved. First, since $\widetilde{u}_{\lambda}\!\in\! X$ and $X\!\hookrightarrow\! L^{2^*}\!(\mathbb{R}^N)$, we have $\widetilde{u}_{\lambda}\!\in\! L^{2^*}\!(\mathbb{R}^N)$, which implies that the critical term satisfies $|\widetilde{u}_{\lambda}|^{2^*\!-2}\widetilde{u}_{\lambda}\!\in\! L^{\frac{2^*}{2^*\!-1}}(\mathbb{R}^N)$. Similarly, by using hypothesis \textit{($B_1$)} and the fact that $a\!\in\! L^{\infty}(\mathbb{R}^N)$, together with $\widetilde{u}_{\lambda}\!\in\! L^{2^*}\!(\mathbb{R}^N)$ and $q\!<\!2^*$, we infer that the subcritical term satisfies $a(x)|\widetilde{u}_{\lambda}|^{q-2}\widetilde{u}_{\lambda}\!\in\! L^{\frac{2^*}{q-1}}(\mathbb{R}^N)$. Moreover, since $V\!\in\! L^\infty_{\mathrm{loc}}(\mathbb{R}^N)$ and $\widetilde{u}_{\lambda}\!\in\! L^{2}_{\mathrm{loc}}(\mathbb{R}^N)$, we also have $V(x)\widetilde{u}_{\lambda}\!\in\! L^{2}_{\mathrm{loc}}(\mathbb{R}^N)$. Therefore, by applying the Brezis-Kato theorem (see \cite{brezis1983}) to the equation
\[
-\Delta \widetilde{u}_{\lambda}=\frac{1}{m(\|\nabla \widetilde{u}_{\lambda}\|_2^2)}\Big(\lambda a(x)|\widetilde{u}_{\lambda}|^{q-2}\widetilde{u}_{\lambda}+|\widetilde{u}_{\lambda}|^{2^*\!-2}\widetilde{u}_{\lambda}-V(x)\widetilde{u}_{\lambda}\Big)\quad \hbox{in}\ \mathbb{R}^N,
\]
we obtain $\widetilde{u}_{\lambda}\!\in\! W^{2,p}_{\mathrm{loc}}(\mathbb{R}^N)$ for every $p\!<\!\frac{2^*}{2^*\!-1}$. By the Sobolev embedding theorem, this yields $\widetilde{u}_{\lambda}\!\in\! C^{0,\theta}_{\mathrm{loc}}(\mathbb{R}^N)$ for some $\theta\!\in\!(0,1)$. At this stage, since $a,V\!\in\! C^{0,\theta}_{\mathrm{loc}}(\mathbb{R}^N)$ by hypotheses \textit{($B_1$)} and \textit{($V_2$)}, and since the nonlinearity $u\!\mapsto\!\lambda a(x)|u|^{q-2}u+|u|^{2^*\!-2}u$ is locally H\"older continuous whenever $u$ is locally H\"older continuous (by using the fact that $q\!>\!2$ and $2^*\!>\!2$), we conclude that the right-hand side of the equation belongs to $C^{0,\theta'}_{\mathrm{loc}}(\mathbb{R}^N)$ for some $\theta'\!\in\!(0,1)$. Therefore, by applying the Schauder estimates to the operator $-\Delta$ on bounded smooth domains, we obtain $\widetilde{u}_{\lambda}\!\in\! C^{2,\eta}_{\mathrm{loc}}(\mathbb{R}^N)$ for some $\eta\!\in\!(0,1)$, as claimed. We point out that this regularity result is also important for the application of the Strong Maximum Principle, which allows us to conclude that the solution is strictly positive in the whole space. We refer the interested reader to \cite[Theorem 5.1, Theorem 5.2 and Proposition 5.1]{ascro12} for further details.
\end{remark}

\subsection{Proof of Theorem \ref{regularid0123} completed}
We know from Proposition \ref{far533a} that $c_{\mathcal{N}_{\lambda}^{-}}\! \to 0$ as $\lambda\!\to\! +\infty$. Let $\widetilde{u}_{\lambda}\!\!\in\! X$ be a solution attaining $c_{\mathcal{N}_{\lambda}^{-}}$. In particular, we observe that
$$c_{\mathcal{N}_{\lambda}^{-}}\! = J_{\lambda}(\widetilde{u}_{\lambda}).$$ It is easy to verify that $\widetilde{u}_{\lambda}\!\in\! \mathcal{N}_{\lambda}$, for each $\lambda>\lambda^*$. Thus, by using the same ideas
discussed in (\ref{eudhyshw132}), we obtain
$$ J_{\lambda}(\widetilde{u}_{\lambda}) = J_{\lambda}(\widetilde{u}_{\lambda}) - \frac{1}{q}J_{\lambda}'(\widetilde{u}_{\lambda})\widetilde{u}_{\lambda} \geq\!\left(\!\frac{q-2}{2q}\!\right)\! \|\widetilde{u}_{\lambda}\|^2\!.$$ Since $J_{\lambda}(\widetilde{u}_{\lambda}) \to 0$,
we conclude that $\|\widetilde{u}_{\lambda}\|\! \to 0$
as $\lambda\!\to\! +\infty$. This completes the proof. \qed

\section{\textbf{Declarations}}

\textbf{Ethical Approval}

It is not applicable.

\textbf{Competing interests}

There are no competing interests.

\textbf{Authors' contributions}

All authors wrote and reviewed this paper.

\textbf{Availability of data and materials}

All the data can be accessed from this article.


\begin{thebibliography}{99}

\bibitem{alves}{\sc C. O. Alves, F. J. S. A. Corr\^ea and T. F. Ma},
\emph{Positive solutions for a quasilinear elliptic equation of Kirchhoff type},
Comput. Math. Appl., 49 (2005) 85-93.

\bibitem{alves2010}{\sc C. O. Alves, F. J. S. A. Corr\^ea and G. M. Figueiredo},
\emph{On a class of nonlocal elliptic problems with critical growth},
Differ. Equ. Appl., 2 (2010) 409-417.

\bibitem{2012a}{\sc A. Azzollini},
\emph{The elliptic Kirchhoff equation in $\mathbb{R}^N$ perturbed by a local nonlinearity},
Differ. Integral Equ., 25 (2012) 543-554.

\bibitem{sieus1}{\sc M. Badiale and E. Serra},
\emph{Semilinear Elliptic Equations for Beginners},
Springer Universitext, Berlin, 2011.

\bibitem{kaduet}{\sc T. Bartsch and Z. Q. Wang},
\emph{Existence and multiplicity results for some superlinear elliptic problems on $\mathbb{R}^N$},
Comm. Partial Differential Equations, 20 (1995) 1725-1741.

\bibitem{benci90}{\sc V. Benci and G. Cerami},
\emph{Existence of positive solutions of the equation $-\Delta u + a(x)u = u^{\frac{N+2}{N-2}}$ in $\mathbb{R}^N$},
J. Funct. Anal., 88 (1990) 90-117.

\bibitem{brezis1983}{\sc H. Brezis and L. Nirenberg},
\emph{Positive solutions of nonlinear elliptic equations involving critical Sobolev exponents},
Comm. Pure Appl. Math., 36 (1983) 437-477.

\bibitem{brown2007}{\sc K. J. Brown and T. F. Wu},
\emph{A fibering map approach to a semilinear elliptic boundary value problem},
Electron. J. Differential Equations, 2007 (2007), Paper No. 69, 9 pp.

\bibitem{chabrowski1995}{\sc J. Chabrowski},
\emph{Concentration-compactness principle at infinity and semilinear elliptic equations involving critical and subcritical Sobolev exponents},
Calc. Var. Partial Differential Equations, 3 (1995) 493-512.

\bibitem{nico31097}{\sc C. Chen, Y. Kuo and T. Wu},
\emph{The Nehari manifold for a Kirchhoff type problem involving sign-changing weight functions},
J. Differential Equations, 250 (2011) 1876-1908.

\bibitem{drab}{\sc P. Dr\'abek and J. Milota},
\emph{Methods of Nonlinear Analysis: Applications to Differential Equations},
Birkh\"auser Advanced Texts, 2nd ed., Basel, 2013.

\bibitem{eisley}{\sc G. Eisley},
\emph{Nonlinear vibrations of beams and rectangular plates},
Z. Angew. Math. Phys., 15 (1964) 167-175.

\bibitem{evans}{\sc L. C. Evans},
\emph{Partial Differential Equations},
Graduate Studies in Mathematics, vol. 19, Amer. Math. Soc., Providence, RI, 1998.

\bibitem{han1}{\sc H. Fan},
\emph{Multiple positive solutions for a class of Kirchhoff type problems involving critical Sobolev exponents},
J. Math. Anal. Appl., 431 (2015) 150-168.

\bibitem{kaye}{\sc F. Faraci and K. Silva},
\emph{On the Brezis-Nirenberg problem for a Kirchhoff type equation in high dimension},
Calc. Var. Partial Differential Equations, 60 (2021), Paper No. 22, 1-33.

\bibitem{bila1}{\sc M. C. Ferreira and P. Ubilla},
\emph{A critical concave-convex Kirchhoff-type equation in $\mathbb{R}^4$ involving potentials which may vanish at infinity},
Ann. Henri Poincar\'e, 23 (2022) 25-47.

\bibitem{kale}{\sc G. M. Figueiredo},
\emph{Existence of a positive solution for Kirchhoff problem type with critical growth via truncation argument},
J. Math. Anal. Appl., 401 (2013) 706-713.

\bibitem{beco7}{\sc G. M. Figueiredo and J. R. S. Junior},
\emph{Multiplicity of solutions for a Kirchhoff equation with subcritical or critical growth},
Differential Integral Equations, 25 (2012) 853-868.

\bibitem{eduardo}{\sc G. M. Figueiredo, E. D. Lima and E. D. Silva},
\emph{Positive solutions for Kirchhoff elliptic problems via Rayleigh quotient in the whole $\mathbb{R}^N$},
J. Math. Anal. Appl., 518 (2023), Paper No. 126651.

\bibitem{ascro12}{\sc G. M. Figueiredo, E. D. Lima, E. D. Silva and J. C. O. Junior},
\emph{Positive solutions for a Kirchhoff type problem with critical growth via nonlinear Rayleigh quotient},
Calc. Var. Partial Differential Equations, 64 (2025) 1-49.

\bibitem{marcel}{\sc M. F. Furtado, L. Oliveira and J. P. Silva},
\emph{Multiple solutions for a Kirchhoff equation with critical growth},
Z. Angew. Math. Phys., 70 (2019), Art. 11.

\bibitem{kavian1993}{\sc O. Kavian},
\emph{Introduction \`a la Th\'eorie des Points Critiques et Applications aux Probl\`emes Elliptiques},
Springer, Berlin, 1993.

\bibitem{kirchhoff}{\sc G. Kirchhoff},
\emph{Mechanik},
Teubner, Leipzig, 1883.

\bibitem{lions1985}{\sc P. L. Lions},
\emph{The concentration-compactness principle in the calculus of variations. The limit case, Part I},
Rev. Mat. Iberoamericana, 1 (1985) 145-201.

\bibitem{lions1985II}{\sc P. L. Lions},
\emph{The concentration-compactness principle in the calculus of variations. The limit case, Part II},
Rev. Mat. Iberoamericana, 1 (1985) 45-121.

\bibitem{mati}{\sc T. F. Ma},
\emph{Remarks on an elliptic equation of Kirchhoff type},
Nonlinear Anal., 63 (2005) 1967-1977.

\bibitem{olimpio}{\sc O. H. Miyagaki, L. C. Paes-Leme and B. M. Rodrigues},
\emph{Multiplicity of positive solutions for the Kirchhoff-type equations with critical exponent in $\mathbb{R}^N$},
Comput. Math. Appl., 75 (2018) 3201-3212.

\bibitem{dei01}{\sc D. Naimen},
\emph{Positive solutions of Kirchhoff type elliptic equations involving a critical Sobolev exponent},
NoDEA Nonlinear Differential Equations Appl., 21 (2014) 885-914.

\bibitem{dei023}{\sc D. Naimen and M. Shibata},
\emph{Two positive solutions for the Kirchhoff type elliptic problem with critical nonlinearity in high dimension},
Nonlinear Anal., 186 (2019) 187-208.

\bibitem{nehari121}{\sc Z. Nehari},
\emph{On a class of nonlinear second-order differential equations},
Trans. Amer. Math. Soc., 95 (1960) 101-123.

\bibitem{nehari212}{\sc Z. Nehari},
\emph{Characteristic values associated with a class of non-linear second-order differential equations},
Acta Math., 105 (1961) 141-175.

\bibitem{pohozaev1965}{\sc S. I. Pohozaev},
\emph{Eigenfunctions of the equation $\Delta u + \lambda f(u) = 0$},
Soviet Math. Dokl., 6 (1965) 1408-1411.

\bibitem{neca4}{\sc S. I. Pohozaev},
\emph{The fibration method for solving nonlinear boundary value problems},
Trudy Mat. Inst. Steklov, 192 (1990) 146-163.

\bibitem{rodules}{\sc P. Pucci and V. D. Radulescu},
\emph{Progress in nonlinear Kirchhoff problems},
Nonlinear Anal., 186 (2019) 1-5.

\bibitem{pucci2016}{\sc P. Pucci and S. Saldi},
\emph{Critical stationary Kirchhoff equations in $\mathbb{R}^N$ involving nonlocal operators},
Rev. Mat. Iberoam., 32 (2016) 1-22.

\bibitem{edcarlos10}{\sc E. D. Silva, M. L. M. Carvalho, J. V. Gon\c{c}alves et al.},
\emph{Critical quasilinear elliptic problems using concave-convex nonlinearities},
Ann. Mat. Pura Appl., 198 (2019) 693-726.

\bibitem{libra12}{\sc E. D. Silva, E. D. Lima and J. C. O. Junior},
\emph{Existence and multiplicity of solutions for Kirchhoff elliptic problems with nondegenerate points via nonlinear Rayleigh quotient in $\mathbb{R}^N$},
Anal. Appl., 23 (2025) 307-358.

\bibitem{silva20243}{\sc E. D. Silva and J. S. Silva},
\emph{Multiplicity of solutions for critical quasilinear Schr\"odinger equations using a linking structure},
Discrete Contin. Dyn. Syst. A, 40 (2020) 5441-5470.

\bibitem{taran}{\sc G. Tarantello},
\emph{On nonhomogeneous elliptic equations involving critical Sobolev exponent},
Ann. Inst. H. Poincar\'e Anal. Non Lin\'eaire, 9 (1992) 281-304.

\bibitem{orig}{\sc P. Villaggio},
\emph{Mathematical Models for Elastic Structures},
Cambridge University Press, Cambridge, 1997.

\bibitem{willem96}{\sc M. Willem},
\emph{Minimax Theorems},
Progress in Nonlinear Differential Equations and their Applications, vol. 24, Birkh\"auser, Boston, 1996.

\bibitem{2020x}{\sc M. Xiang, B. Zhang and V. D. R\u{a}dulescu},
\emph{Superlinear Schr\"odinger-Kirchhoff type problems involving the fractional $p$-Laplacian and critical exponent},
Adv. Nonlinear Anal., 9 (2020) 690-709.

\end{thebibliography}
\end{document}